\documentclass[10pt]{article}
\usepackage{amscd,amssymb,amsthm,amsmath,epsfig,boxedminipage,bm,graphicx}
\usepackage[authoryear,round]{natbib}
\usepackage{placeins}
\usepackage{float}
\usepackage{algorithm,algpseudocode,booktabs,needspace,url}
\algnewcommand{\algorithmicbreak}{\textbf{break}}


\newtheorem{claim}{\bf \t}[part]

\usepackage{color}
\usepackage{xcolor}
\usepackage[UTF8,fontset=fandol,linespread=1,autoindent=false]{ctex}
\usepackage{unicode-math}
\DeclareMathSizes{10}{10}{7.5}{6}
\DeclareMathSizes{8.5}{8.5}{6.375}{5.1}

\makeatletter
\renewcommand\normalsize{%
  \@setfontsize\normalsize{10}{13}%
  \abovedisplayskip 13pt plus 2pt minus 2pt
  \belowdisplayskip 13pt plus 2pt minus 2pt
  \abovedisplayshortskip 0pt plus 2pt
  \belowdisplayshortskip 13pt plus 2pt minus 2pt
  \let\@listi\@listI}
\renewcommand\small{\@setfontsize\small{8.5}{12}}
\renewcommand\footnotesize{\@setfontsize\footnotesize{8.5}{11.5}}
\normalsize
\def\@afterindentfalse{\let\if@afterindent\iffalse}
\def\@listI{\leftmargin\leftmargini\parsep0pt
  \topsep13pt plus 2pt minus 2pt\itemsep0pt}
\let\@listi\@listI
\def\@listii{\leftmargin\leftmarginii\parsep0pt\topsep0pt\itemsep0pt}
\def\@listiii{\leftmargin\leftmarginiii\parsep0pt\topsep0pt\itemsep0pt}
\let\manuscript@appendixseccntformat\@seccntformat
\renewcommand\@seccntformat[1]{\csname the#1\endcsname.\quad}
\renewcommand\section{\@startsection{section}{1}{\z@}%
  {-26pt plus -2pt minus -2pt}{13pt plus 1pt}%
  {\normalfont\fontsize{12}{13}\selectfont\bfseries}}
\renewcommand\subsection{\@startsection{subsection}{2}{\z@}%
  {-26pt plus -2pt minus -2pt}{13pt plus 1pt}%
  {\normalfont\fontsize{12}{13}\selectfont\bfseries}}
\renewcommand\subsubsection{\@startsection{subsubsection}{3}{\z@}%
  {-13pt plus -2pt minus -2pt}{0.01pt}%
  {\normalfont\fontsize{10}{13}\selectfont\bfseries}}
\newcommand\formatappendixheading[1]{%
  \setbox\z@\vbox{#1}%
  \setbox\tw@\vbox{\fontsize{12}{13}\selectfont#1}%
  \ht\tw@=\ht\z@
  \dp\tw@=\dp\z@
  \box\tw@}
\AddToHook{cmd/appendix/after}{%
  \let\@seccntformat\manuscript@appendixseccntformat
  \g@addto@macro\th@referenceplain{\thm@preskip=0pt\thm@postskip=0pt}%
  \renewcommand\section{\@startsection{section}{1}{\z@}%
    {-13pt plus -2pt minus -2pt}{0.01pt}%
    {\normalfont\fontsize{10}{13}\selectfont\bfseries\formatappendixheading}}%
  \renewcommand\subsection{\@startsection{subsection}{2}{\z@}%
    {-13pt plus -2pt minus -2pt}{0.01pt}%
    {\normalfont\fontsize{10}{13}\selectfont\bfseries}}}
\renewenvironment{abstract}{%
  \fontsize{10}{15}\selectfont
  \begin{center}%
    \bfseries\abstractname\vspace{-.5em}\vspace{\z@}%
  \end{center}%
  \list{}{\leftmargin30pt\rightmargin30pt\listparindent0pt
    \itemindent0pt\parsep0pt\topsep3pt}%
  \item\relax
}{\endlist}
\makeatother
\newtheoremstyle{referenceplain}{13pt}{13pt}{\itshape}{0pt}%
  {\bfseries}{.}{0.5em}{}
\theoremstyle{referenceplain}
\usepackage{caption}
\DeclareCaptionFont{referencecaption}{\fontsize{8.5}{12}\selectfont}
\makeatletter
\renewcommand{\hyper@natanchorstart}[1]{%
  }
\renewcommand{\hyper@natlinkstart}[1]{%
  \leavevmode
  }
\renewcommand{\hyper@natlinkend}{}
\DeclareRobustCommand{\citelink}[2]{\hyper@natlinkstart{#1}#2\hyper@natlinkend}
\makeatother

\renewcommand{\abstractname}{Abstract}

\renewcommand{\tablename}{Table}

\newtheorem{Corollary}{Corollary}[part]
\newtheorem{Definition}{Definition}[part]

\newtheorem{Proposition}{Proposition}[part]

\newtheorem{Theorem}{Theorem}[part]

\numberwithin{Assumption}{section} \numberwithin{Corollary}{section}
\numberwithin{Definition}{section} \numberwithin{equation}{section}
\numberwithin{Example}{section} \numberwithin{Lemma}{section}
\numberwithin{Proposition}{section} \numberwithin{Remark}{section}
\numberwithin{Theorem}{section}

\def\text#1{{\rm #1}}

\begin{document}
	\title{\fontsize{18}{22}\selectfont\bfseries Learning Exploratory Equilibrium Mean--Variance Strategies under Position Constraints\\}
	\author{%
		{\bfseries Kun Wang\textsuperscript{a}, Fu Zhang\textsuperscript{a,*}}\\[3pt]
		{\normalsize\itshape \textsuperscript{a} University of Shanghai for Science and Technology, Shanghai, China}\\
		{\small \textsuperscript{*} Corresponding author.}\\
		{\small \textit{E-mail addresses:} 15168901600@163.com (K.~Wang), fuzhang82@gmail.com (F.~Zhang).}%
	}

	\date{}
	\maketitle
	\vspace{-24pt}
	
	\begin{center}
		\begin{abstract}
			This paper studies a continuous-time exploratory equilibrium mean–variance portfolio problem with the risky-asset position restricted to [0,L], where the position constraint applies to the support of the policy distribution. An entropy term in the criterion encourages exploration, while the equilibrium formulation accounts for the time inconsistency of mean–variance preferences. We derive the constrained extended HJB system, show that its local entropy-regularized optimization problem admits a unique truncated-Gaussian optimizer, and provide a semi-analytical expression for the optimizer. This characterization guides the construction of an actor–critic algorithm with a B-spline location actor and two neural-network critics. In a Gaussian mean-return model, the learned policy is close to an independently computed constrained equilibrium benchmark. We compare polynomial, B-spline, radial basis function (RBF), and neural-network representations of the Gaussian location function, along with stage-wise refinements initialized from the polynomial actor. The polynomial, B-spline, and RBF representations achieve comparable accuracy, while polynomial initialization improves the performance of the neural-network actor. We also examine the effects of the position upper bound, exploration weight, and risk-aversion coefficient on the learned policy and portfolio.
			
			{\fontsize{8.5}{12}\selectfont\noindent\textbf{Keywords:} mean--variance portfolio selection; equilibrium strategy; exploratory reinforcement learning; position constraints; entropy regularization; truncated-Gaussian policy.\par}
			{\fontsize{8.5}{12}\selectfont\noindent\textbf{JEL classification:} G11, C61, C63.\par}
		\end{abstract}
	\end{center}

	\section{Introduction}
	\setcounter{equation}{0}\setcounter{Assumption}{0} \setcounter{Theorem}{0}
	\setcounter{Proposition}{0}\setcounter{Corollary}{0}\setcounter{Lemma}{0}
	
	\nocite{Black1972,FrazziniPedersen2014,JagannathanMa2003,CvitanicKaratzas1992,Shirakawa1994,LiZhouLim2002,CuiGaoLi2014,ZhangChen2016,ZhangLi2023,EkelandPirvu2008,EkelandMbodjiPirvu2012,Yong2011,Yong2012,BasakChabakauri2010,BjorkMurgociZhou2014,BjorkKhapkoMurgoci2017,DaiJinKouXu2021,ZhangChenJinLi2021}

	\begingroup
	\XeTeXcharclass"2019=0\relax
	\citelink{Markowitz1952}{Markowitz’s (1952)} mean–variance formulation laid the foundation for modern portfolio selection. \citelink{Tobin1958}{Tobin (1958)} extended this framework by incorporating a risk-free asset into portfolio choice and establishing the portfolio separation theorem. Research on dynamic portfolio selection began to take shape in the late 1960s, with \citelink{Mossin1968}{Mossin (1968)} and \citelink{Samuelson1969}{Samuelson (1969)} studying multiperiod investment decisions and \citelink{Merton1969}{Merton (1969}, \citelink{Merton1971}{1971)} developing continuous-time models of portfolio selection and consumption. Within the mean–variance literature, \citelink{Merton1972}{Merton (1972)} derived an analytical expression for the efficient portfolio frontier. Later, \citelink{LiNg2000}{Li and Ng (2000)} developed a tractable formulation for multiperiod mean–variance portfolio selection, and \citelink{ZhouLi2000}{Zhou and Li (2000)} established a continuous-time stochastic linear–quadratic framework for the problem. \citelink{CuiGaoLiShi2022}{Cui et al. (2022)} review subsequent
	developments in multi-period mean–variance portfolio selection.
	
	Mean–variance analysis is appealing partly because it separates expected performance from risk and lets the risk-aversion coefficient capture the investor’s attitude toward uncertainty (see, e.g., \citelink{Markowitz1952}{Markowitz, 1952}; \citelink{Tobin1958}{Tobin, 1958}; \citelink{sharpe1963simplified}{Sharpe, 1963}; \citelink{samuelson1970fundamental}{Samuelson, 1970}; \citelink{chamberlain1983characterization}{Chamberlain, 1983}). In a dynamic setting, however, the decision variable is not a fixed portfolio weight but a strategy adapted to the information available over time. When the investment opportunity set changes with market conditions—for example, through expected returns, volatility, or interest rates—the portfolio rule must respond to the state and account for how current positions affect the distribution of the terminal outcome (see, e.g., \citelink{Hakansson1971}{Håkansson, 1971}; \citelink{bajeux1998dynamic}{Bajeux-Besnainou and Portait, 1998}; \citelink{lim2002meanvariance}{Lim and Zhou, 2002}; \citelink{zhouyin2003regime}{Zhou and Yin, 2003}; \citelink{BasakChabakauri2010}{Basak and Chabakauri, 2010}; \citelink{DaiJinKouXu2021}{Dai et al., 2021}). The problem is therefore intertemporal: a strategy is judged both by its instantaneous return–risk trade-off and by how it adjusts as market conditions evolve over the investment horizon.
	
	\textcolor{black}{
	Portfolio constraints have both economic and mathematical implications for portfolio selection. \citelink{Black1972}{Black (1972)} and \citelink{FrazziniPedersen2014}{Frazzini and Pedersen (2014)} examined the effects of borrowing restrictions and margin requirements in a single-period equilibrium model and a discrete-time framework, respectively, showing how such constraints can affect portfolio choices and equilibrium asset prices. \citelink{Shirakawa1994}{Shirakawa (1994)} studied an optimal consumption and portfolio-selection problem in a finite-horizon, discrete-time incomplete market, with upper and lower bounds on stock holdings. A martingale approach was used to establish duality between the primal and dual control problems. In a discrete-time multi-period setting, \citelink{CuiGaoLi2014}{Cui et al. (2014)} characterized the value function as piecewise quadratic and derived a piecewise linear optimal policy. They also identified a time-varying wealth threshold that determines how the optimal portfolio varies with the investor’s wealth. In a continuous-time setting, \citelink{CvitanicKaratzas1992}{Cvitanić and Karatzas (1992)} studied portfolio selection under convex constraints, including short-sale restrictions and differences between borrowing and lending rates. They developed a convex duality framework that transforms the constrained problem into a family of unconstrained problems, and characterized optimal strategies using martingale methods and convex analysis. \citelink{Zariphopoulou1992}{Zariphopoulou (1992)} studied an investment-consumption model with transaction fees and Markov-chain parameters using dynamic programming. She showed that the value function is the unique viscosity solution of a system of variational inequalities with gradient constraints. \citelink{LiZhouLim2002}{Li, Zhou, and Lim (2002)} formulated the no-shorting problem as a constrained stochastic linear-quadratic (LQ) control problem. The nonnegativity constraint prevents the standard Riccati-equation approach based on completing the square from being applied directly, and the associated HJB equation does not admit a smooth solution. They addressed this difficulty by constructing a continuous function from two Riccati equations and proving that it is a viscosity solution of the HJB equation. \citelink{Peng1992}{Peng (1992)} studied stochastic control problems whose cost function is defined through a BSDE. He established a generalized dynamic programming principle and showed that the value function is a viscosity solution of the associated HJB equation. For constrained mean–variance portfolio selection, \citelink{HuZhou2005}{Hu and Zhou (2005)} used BSDE methods to study the problem with random market coefficients and a no-short-selling constraint. \citelink{HuShiXu2022}{Hu, Shi, and Xu (2022)} extended the constrained stochastic LQ framework to regime-switching settings and applied it to portfolio selection. Further studies on constrained mean–variance portfolio selection can be found in \citelink{ZhangChen2016}{Zhang and Chen (2016)} and \citelink{ZhangLi2023}{Zhang and Li (2023)}. These studies show that portfolio constraints can alter the attainable risk–return trade-off and affect how optimal holdings depend on wealth. They also illustrate that the appropriate mathematical treatment depends on how the constraints enter the model, with methods including convex duality, viscosity solutions, and BSDEs.}
	
	Dynamic mean–variance problems are time-inconsistent because the conditional variance contains the square of a conditional expectation, making the investor’s continuation preferences depend on the evaluation time. A strategy selected at the initial date may therefore differ from the one preferred at a later date. The equilibrium approach represents the investor’s decision makers at different times as players in a continuous-time game. Related equilibrium formulations for broader time-inconsistent portfolio and control problems were also studied by \citelink{EkelandPirvu2008}{Ekeland and Pirvu (2008)}, \citelink{EkelandMbodjiPirvu2012}{Ekeland et al. (2012)}, and \citelink{Yong2011}{Yong (2011}, \citelink{Yong2012}{2012)}. For mean–variance portfolio selection, \citelink{BasakChabakauri2010}{Basak and Chabakauri (2010)} used the law of total variance to derive a tractable recursive formulation of the mean–variance objective, which allows the associated HJB equation to be obtained through dynamic programming. \citelink{BjorkKhapkoMurgoci2017}{Björk et al. (2017)} developed a general framework for time-inconsistent problems, interpreting an equilibrium policy as a subgame-perfect Nash equilibrium among the investor’s current and future selves. Their one-off deviation analysis over an infinitesimal time interval characterizes equilibrium policies through the absence of profitable deviations and leads to an extended HJB system. For log returns, \citelink{DaiJinKouXu2021}{Dai et al. (2021)} studied the dynamic mean–variance problem, while \citelink{ZhangChenJinLi2021}{Zhang et al. (2021)} considered an open-loop equilibrium strategy.
	
	Exploratory reinforcement learning in continuous time allows the controller to choose a distribution over actions rather than a single action. \citelink{WangZariphopoulouZhou2020}{Wang et al. (2020)} cast this idea as an entropy-regularized relaxed stochastic control problem and show that, in the linear–quadratic setting, the optimal distribution is Gaussian. Learning such a policy requires both evaluating it and improving it. \citelink{JiaZhou2022}{Jia and Zhou (2022a)} develop martingale-based policy evaluation and temporal-difference methods; their companion paper \citelink{JiaZhou2022ActorCritic}{(2022b)} derives policy-gradient representations and actor–critic algorithms. Further applications in stochastic optimization and finance are discussed by \citet{Jaimungal2022} and \citet{HamblyXuYang2023}.
	
	For mean–variance portfolio choice, \citet{WangZhou2020} apply exploratory control to a precommitted problem and derive a Gaussian feedback policy, together with a policy-improvement result. The time inconsistency of the criterion leads \citelink{DaiDongJia2023}{Dai et al. (2023)} to a different solution concept: rather than learning a precommitted policy, they seek an equilibrium strategy. In an incomplete market with an observable factor, they obtain a semi-analytical Gaussian policy whose mean coincides with the corresponding non-exploratory equilibrium policy. For a Gaussian mean-return model, they also prove convergence of a policy-iteration algorithm, although the usual policy-improvement argument is unavailable. \citelink{WuLi2024}{Wu and Li (2024)} consider the precommitted problem in a regime-switching market with an unobservable regime. They use filtering to incorporate the conditional probability of the hidden regime into the state and develop an actor–critic algorithm. Their leverage restriction is imposed only when the learned policy is implemented, rather than in the exploratory optimization itself.
	
	Our paper is motivated by the practical restrictions investors face when taking positions in risky assets. Unlike \citelink{DaiDongJia2023}{Dai et al. (2023)}, where risky-asset positions are unrestricted, we confine admissible positions to the interval \([0,L]\), thereby ruling out short selling and limiting leverage. In continuous-time mean–variance portfolio selection, the time inconsistency of the investment objective calls for an equilibrium rather than a precommitted strategy when investors are free to revise their decisions over time. To encourage exploration, we introduce entropy regularization and consider randomized strategies supported on the feasible position interval. The position constraint changes the local optimization problem in the extended HJB system, giving rise to a truncated Gaussian distribution rather than an unrestricted Gaussian distribution. For the Gaussian mean return model, we derive a semi-analytical expression for the exploratory equilibrium strategy. Based on this policy structure, we develop an actor–critic reinforcement learning algorithm to approximate the equilibrium strategy and its associated value functions. Numerical experiments are then conducted to examine the learning performance and the effects of position constraints and exploration on investment outcomes.
	
	The main contributions of this paper can be summarized as follows:
	
	\begingroup
	\renewcommand{\labelenumi}{(\roman{enumi})}
	\setlength{\leftmargini}{20.8pt}
	\setlength{\labelsep}{5.4pt}
	\setlength{\partopsep}{0pt}
	\begin{enumerate}
		\item Constrained equilibrium strategy characterization. We formulate the exploratory mean–variance problem on the bounded action space \([0,L]\) and derive the corresponding constrained extended HJB system. The local entropy-regularized optimization problem has a unique optimizer, given by a Gaussian density truncated to \([0,L]\). Theorem 3.1 provides a verification result. For the Gaussian mean-return model, the equilibrium characterization is further reduced to a PDE system for \(h_L^*\) and \(U_L^*\), from which semi-analytical expressions for the pre-truncation location and scale parameters are obtained.
		\item Reduction in the dimension of value-function approximation. Since the dynamics of the cumulative log return do not depend on its current level, the value function and the auxiliary function take the forms \(V^*(t,R,X)=R+U_L^*(t,X)\) and \(g^*(t,R,X)=R+h_L^*(t,X)\). The dependence on the cumulative log-return \(R\) is therefore explicit. Rather than approximating two functions of \((t,R,X)\), the critics only need to learn \(U_L^*\) and \(h_L^*\) as functions of \((t,X)\).
		\item Construction of an actor–critic algorithm. Based on the truncated-Gaussian policy, we develop an actor–critic algorithm with a B-spline location actor and two neural-network critics. Policy evaluation uses temporal-difference updates, while the actor is updated using a smoothing-functional gradient estimate. This keeps policy learning within the truncated-Gaussian family identified by the theoretical analysis, rather than requiring the algorithm to learn an unrestricted action distribution. We also test different actor representations, including polynomial, radial basis function (RBF), and neural-network representations, and compare their learning performance.
		\item Effects of position constraints on portfolio decisions. The numerical experiments examine how the upper bound \(L\) affects the learned equilibrium policy and the resulting portfolio. For the parameter settings considered, increasing a restrictive upper bound raises risky-asset exposure and terminal risk, but the changes become smaller as the bound is relaxed further. The results show that position constraints affect not only the range of feasible positions but also the distribution of the exploratory policy and its risk–return characteristics.
	\end{enumerate}
	\endgroup
	
	The remainder of the paper is organized as follows. Section 2 introduces the market model, relaxed controls, and the entropy-regularized mean–variance criterion. Section 3 characterizes the constrained exploratory equilibrium and derives the truncated-Gaussian policy, including semi-analytical expressions for its pre-truncation parameters in the Gaussian mean-return model. Section 4 presents the learning algorithm. Section 5 compares the learned policy with the constrained benchmark and examines the effects of actor parameterization, position bounds, exploration weight, risk aversion, and noisy state observations. Section 6 concludes. Technical derivations and supplementary results are collected in the appendices.
	\par
	\endgroup

	\section{Problem formulation}
	\label{sec:problem-formulation}
	
	We specify the constrained portfolio model, its relaxed-control extension, and the entropy-regularized mean--variance criterion on a finite horizon \([0,T]\), \(T>0\). Let \((\Omega,\mathcal F,\mathbb P,\{\mathcal F_t\}_{0\leq t\leq T})\) be a complete filtered probability space satisfying the usual conditions. The independent one-dimensional Brownian motions \(B_t\), \(\widetilde B_t\), and \(\bar B_t\) drive, respectively, the risky asset, the independent component of state noise, and exploratory randomization.
	
	\subsection{Market model and position constraints}
	
	The market consists of one risk-free asset and one risky asset. The price process of the risk-free asset \(S_t^0\) satisfies
	\[
	\frac{dS_t^0}{S_t^0}=r\,dt,
	\]
	where \(r>0\) is the constant risk-free interest rate. The price process of the risky asset \(S_t\) is given by
	\[
	\frac{dS_t}{S_t}=\mu(t,X_t)\,dt+\sigma(t,X_t)\,dB_t,
	\]
	where \(X_t\) is an observable market state variable, and \(\mu(t,X_t)\) and \(\sigma(t,X_t)\) denote the instantaneous return and volatility of the risky asset, respectively. The market state process \(X_t\) follows
	\[
	dX_t=b_X(t,X_t)\,dt+\nu(t,X_t)\left(\rho\,dB_t+\sqrt{1-\rho^2}\,d\widetilde B_t\right),
	\]
	where \(\rho\in[-1,1]\) denotes the correlation coefficient between the stock return noise and the state noise. Thus the component of state innovation driven by \(B_t\) is correlated with the risky-asset return, while the component driven by \(\widetilde B_t\) is independent of it.
	
	Throughout this paper, we assume that \(\mu\), \(\sigma\), \(b_X\), and \(\nu\) are continuous, locally Lipschitz in the state variable, and satisfy suitable linear-growth and moment-integrability conditions. Moreover, we assume that there exist constants \(\underline\sigma>0\) and \(\underline\nu>0\) such that
	\[
	\sigma(t,x)\geq \underline\sigma,\qquad \nu(t,x)\geq \underline\nu,\qquad (t,x)\in[0,T]\times\mathbb R.
	\]
	The two lower bounds rule out degeneracy in the risky-asset volatility and the market-state diffusion coefficient, respectively. These conditions ensure well-posed controlled state equations and the required moment and integrability properties for admissible controls and policies.
	
	Let \(W_t\) denote the self-financing wealth process, with \(W_0>0\), and let \(u_t\) be the fraction invested in the risky asset; values above one correspond to leveraged positions. The remaining wealth is invested in the risk-free asset, so the portfolio is fully specified by the scalar control \(u_t\).
	
	In contrast to the unconstrained case \(u_t\in\mathbb R\) in \citet{DaiDongJia2023}, we impose the position constraint
	\[
	u_t\in[0,L],\qquad L>0.
	\]
	When \(L=1\), both short selling and leverage are prohibited; when \(L>1\), short selling remains prohibited and leverage is bounded.
	
	For a given ordinary control \(u_t\in[0,L]\), the self-financing wealth process satisfies
	\[
	\frac{dW_t}{W_t}=\left[r+\big(\mu(t,X_t)-r\big)u_t\right]dt+\sigma(t,X_t)u_t\,dB_t.
	\]
	Define
	\[
	R_t=\log W_t
	\]
	as the log-wealth, or equivalently the log-return process, of the portfolio. By It\^{o}'s formula, we have
	\begin{equation}
	\label{eq:ordinary-log-return}
	dR_t=
	\left[
	r+\big(\mu(t,X_t)-r\big)u_t
	-\frac12\sigma^2(t,X_t)u_t^2
	\right]dt
	+\sigma(t,X_t)u_t\,dB_t.
	\end{equation}
	
	\subsection{Relaxed controls and exploratory dynamics}
	\label{sec:relaxed-controls}
	
	\textcolor{black}{
	Let \(T\) be the investment horizon. Following \citet{DaiJinKouXu2021}, we consider the dynamic mean–variance criterion for the terminal log-return \(R_T\), given by
	\begingroup
	\setlength{\abovedisplayshortskip}{\abovedisplayskip}
	\[
	\mathbb E_t[R_T]-\frac{\gamma}{2}\operatorname{Var}_t[R_T].
	\]
	\endgroup
	Here, \(\mathbb E_t[\cdot]\) and \(\operatorname{Var}_t[\cdot]\) denote the conditional expectation and variance at time \(t\), respectively, and \(\gamma>0\) is the risk-aversion coefficient. This criterion balances the expected terminal log-return against its associated risk. We incorporate randomization into this mean–variance formulation by allowing the risky-asset position to be drawn from a probability distribution over the admissible set.}

	{\color{black}
	Following the exploratory stochastic control framework of \citet{WangZariphopoulouZhou2020}, we randomize the control action by drawing the position \(u_t\) from a probability distribution over the admissible set \([0,L]\). Specifically, we consider stochastic policies of the feedback form
	$$
	\pi:(t,R,X)\in[0,T]\times\mathbb R\times\mathbb R
	\longmapsto
	\pi(\cdot\mid t,R,X)\in\mathcal P([0,L]),
	$$
	where \(\mathcal P([0,L])\) denotes the collection of probability density functions supported on \([0,L]\). Thus, conditional on the current time, log-return, and state variable, the investment position is randomized according to the density \(\pi(\cdot\mid t,R,X)\). This distribution-valued formulation is consistent with the classical relaxed-control framework \citep{FlemingNisio1984,Zhou1992}. Throughout the paper, \(\pi\) denotes a stochastic policy rather than the mathematical constant Pi.
	}
	
	For any \(\pi\in\mathcal P([0,L])\), define its first and second moments by
	\[
	\bar u^\pi=\int_0^L u\pi(u)\,du,\qquad
	q^\pi=\int_0^L u^2\pi(u)\,du.
	\]
	The corresponding variance is
	\[
	v^\pi
	=
	q^\pi-(\bar u^\pi)^2.
	\]
	The first moment is the average risky position under the policy, and the second moment enters the local quadratic variation of wealth and log-return.
	
	For brevity, along the controlled state process we write
	\[
	\pi_t:=\pi(\cdot\mid t,R_t,X_t),
	\]
	with corresponding moments \(\bar u^{\pi_t}\), \(q^{\pi_t}\), and \(v^{\pi_t}\).

	Randomizing the action changes more than the effective risky position. In the present state-dependent market, the stock-return noise and the state innovation are correlated through \(B_t\). Hence an exploratory representation must preserve not only the local mean and variance of the portfolio return, but also its local covariance with the state process. In particular, replacing \(u_t\) in \eqref{eq:ordinary-log-return} by the policy mean \(\bar u^{\pi_t}\) would generally fail to reproduce the quadratic variation generated by randomized actions.

	Following the relaxed-control construction of \citet{DaiDongJia2023}, the additional randomness induced by sampling from \(\pi_t\) is represented by a Brownian motion \(\bar B_t\) independent of the market noises \(B_t\) and \(\widetilde B_t\). The \(B_t\)-component preserves the covariance between portfolio return and the state process, whereas the independent \(\bar B_t\)-component accounts for the additional variance generated by exploration. The coefficients are therefore determined by matching the local mean, variance, and covariance of the randomized short-time return increment.
	
	For a fixed control \(u\), a short-time log-return increment is
	$$
		\Delta R_t
		=
		\left[
		r + (\mu-r)u - \frac{1}{2}\sigma^2 u^2
		\right]\Delta t
		+ \sigma u \Delta B_t .
	$$
	
	The relaxed-control argument of \citet{DaiDongJia2023} gives
	$$
		\mathbb{E}[\Delta R_t]
		=
		\left[
		r + (\mu-r)\bar u^\pi
		- \frac{1}{2}\sigma^2 q^\pi
		\right]\Delta t,
	$$
	and
	$$
		\operatorname{Var}[\Delta R_t]
		=
		\sigma^2 q^\pi \Delta t
		+ o(\Delta t).
	$$
	The covariance with the state increment is
	$$
		\operatorname{Cov}[\Delta R_t,\Delta X_t]
		=
		\rho \nu \sigma \bar u^\pi \Delta t.
	$$
	These local moments determine the relaxed-control representation below.
	The associated exploratory log-return process is
	\begin{equation}
	\label{eq:exploratory-return}
	\begin{aligned}
		dR_t^\pi
		=&\left[
		r+\big(\mu(t,X_t)-r\big)\bar u^{\pi_t}
		-\frac12\sigma^2(t,X_t)q^{\pi_t}
		\right]dt \\
		&+\sigma(t,X_t)\left[
		\bar u^{\pi_t}\,dB_t
		+
		\sqrt{
			q^{\pi_t}-(\bar u^{\pi_t})^2
		}\,d\bar B_t
		\right].
	\end{aligned}
	\end{equation}
	Here, \(\bar B_t\) is independent of \(B_t\) and \(\widetilde B_t\) and represents exploratory randomization; its coefficient is determined by \(v^{\pi_t}\). Equation~\eqref{eq:exploratory-return} matches the local mean, variance, and covariance above; only the \(dB_t\) term generates covariance with the state.
	
	For a smooth test function \(\varphi=\varphi(t,R,X)\) and deterministic control \(u\in[0,L]\), let \(\mathcal A_t^u\) be the infinitesimal generator of \((R_t,X_t)\):
	\[
	\begin{aligned}
		\mathcal A_t^u \varphi
		=&
		\left[
		r+\big(\mu(t,X)-r\big)u-\frac12\sigma^2(t,X)u^2
		\right]\partial_R\varphi
		+b_X(t,X)\partial_X\varphi \\
		&+\frac12\sigma^2(t,X)u^2\partial_{RR}\varphi
		+\rho\nu(t,X)\sigma(t,X)u\,\partial_{RX}\varphi
		+\frac12\nu^2(t,X)\partial_{XX}\varphi .
	\end{aligned}
	\]
	Under a relaxed control \(\pi\in\mathcal P([0,L])\), the corresponding generator is
	\[
	\mathcal A_t^\pi\varphi
	=
	\int_0^L \mathcal A^u\varphi\,\pi(u)\,du.
	\]
	Thus, \(\mathcal A_t^\pi\) averages the deterministic-control generator with respect to \(\pi\).

	\subsection{Entropy-regularized mean--variance criterion and admissibility}
	\label{sec:criterion-admissibility}
	
	Following \citet{WangZariphopoulouZhou2020}, define the entropy-regularized mean--variance objective for terminal log-return \(R_T^\pi\) by
	\[
	J(t,R_t^\pi,X_t^\pi;\pi)
	=
	\mathbb E_{t}
	\left[
	R_T^\pi
	+
	\lambda\int_t^T H(\pi_s)\,ds
	\right]
	-\frac{\gamma}{2}
	\operatorname{Var}_{t}
	\left[
	R_T^\pi
	\right],
	\]
	where $H$ is the Shannon differential entropy \citep{CoverThomas2012} defined as
	\[
	H(\pi)=-\int_0^L \pi(u)\log\pi(u)\,du
	\]
	with the convention \(0\log 0=0\). Here \(\gamma>0\) is the risk-aversion coefficient and \(\lambda>0\) is the exploration weight (temperature). The entropy is integrated over time because the policy is selected dynamically. It is evaluated under the same conditional expectation as terminal log-return, whereas the variance is computed conditionally at the current time. Because of the conditional variance term, the criterion is time-inconsistent; Section 3 adopts an equilibrium formulation rather than a precommitted dynamic-programming solution.

	For a given initial time \(t\in[0,T]\), a feedback policy
	\[
	\pi=\{\pi_s,\ t\leq s\leq T\}
	\]
	is admissible if the following conditions hold:
	
	\begin{enumerate}
		\item[(i)] For any \(s\in[t,T]\), \(\pi_s=\pi(s,R_s^\pi,X_s)\in\mathcal P([0,L])\), where \(\mathcal P([0,L])\) is the class of probability densities supported on \([0,L]\) defined in Section~2.2;
		
		\item[(ii)] The mapping \(\pi(s,R_s,X_s)\) is measurable and for any initial value $(t, R, X)$ the corresponding state equation admits a unique strong solution;
		
		\item[(iii)] The entropy term is integrable, namely,
		\(
		\mathbb E_t\left[\int_t^T |H(\pi_s)|\,ds\right]<\infty,
		\)
	\item[(iv)] \(
		\mathbb{E}_t \left[ \int_t^T \int_0^L |\sigma_s u|^2 \pi_s(u) \, \mathrm{d}u \, \mathrm{d}s \right]
		+ \mathbb{E}_t \left[ \int_t^T \int_0^L |(\mu_s - r)u| \pi_s(u) \, \mathrm{d}u \, \mathrm{d}s \right] < \infty.
		\)
	\end{enumerate}
	Conditions (iii)--(iv) ensure finiteness of the entropy contribution and the controlled drift and diffusion terms. Because \([0,L]\) is bounded, the conditions involving \(u\) and \(u^2\) follow under the stated growth and moment-integrability assumptions; the entropy condition remains explicit.
	
	\subsection{Equilibrium definition}
	
	For simplicity, denote \(\mathcal P_L:=\mathcal P([0,L]).\) Let $\pi^*$ be an admissible exploratory feedback policy. For any
	$t\in[0,T)$, any initial state $(R,X)$, and {\color{black}any admissible local perturbation $v\in\mathcal P_L$,} define the one-shot perturbed policy $\pi^{h,v}$ by
	\[
	\pi^{h,v}_s
	=
	\begin{cases}
		v, & t\le s<t+h,\\
		\pi^*_s, & t+h\le s\le T,
	\end{cases}
	\]
	where $h>0$ is sufficiently small.
	
	\begin{Definition}[Constrained exploratory equilibrium strategy]
		\label{def:constrained-equilibrium}
		An admissible policy $\pi^*$ is called a constrained exploratory equilibrium strategy if,
		for any $t\in[0,T)$, any initial state $(R,X)$, and any admissible local perturbation
		$v\in\mathcal P_L$, it holds that
		\[
		\liminf_{h\downarrow 0}
		\frac{
			J(t,R,X;\pi^*)-J(t,R,X;\pi^{h,v})
		}{h}
		\ge 0 .
		\]
	\end{Definition}
	
	The condition rules out profitable infinitesimal deviations and defines the equilibrium notion used below.
	
	For a fixed admissible policy $\pi$, define
	\[
	V^\pi(t,R,X):=J(t,R,X;\pi),
	\qquad
	g^\pi(t,R,X):=\mathbb E_{t}[R_T^\pi].
	\]
	The auxiliary function $g^\pi$ is required to close the extended HJB system induced by the variance term.
	
	\section{Constrained exploratory equilibrium characterization}
	
	This section formulates the constrained exploratory equilibrium condition, derives the associated extended HJB system, and characterizes the equilibrium policy on \([0,L]\).
	
	\subsection{Constrained extended HJB system}

	Throughout this section, we assume that the extended HJB system admits a sufficiently smooth solution.
	
	Let
	\[
	V^*(t,R,X):=V^{\pi^*}(t,R,X),
	\qquad
	g^*(t,R,X):=g^{\pi^*}(t,R,X).
	\]
	Formally, a constrained exploratory equilibrium strategy \(\pi^*\) yields \((V^*,g^*)\) satisfying
	\begin{equation}
		\label{eq:extended-HJB}
		\begin{cases}
			\displaystyle
			\partial_t V^*
			+
			\sup_{\pi\in\mathcal P_L}
			\left\{
			\mathcal A^\pi V^*
			+\gamma g^*\mathcal A^\pi g^*
			-\dfrac{\gamma}{2}\mathcal A^\pi (g^*)^2
			+\lambda \mathcal H(\pi)
			\right\}
			=0,\\[0.35cm]
			\displaystyle
			\partial_t g^*
			+
			\mathcal A^{\pi^*}g^*=0,\\[0.2cm]
			V^*(T,R,X)=R,\qquad g^*(T,R,X)=R,
		\end{cases}
	\end{equation}
	
	The equilibrium policy satisfies the pointwise maximization condition
	\[
	\pi^*
	=
	\arg\max_{\pi\in\mathcal P_L}
	\left\{
	\mathcal A^\pi V^*
	+\gamma g^*\mathcal A^\pi g^*
	-\frac{\gamma}{2}\mathcal A^\pi (g^*)^2
	+\lambda \mathcal H(\pi)
	\right\}.
	\]
	
	The log-wealth dynamics and the criterion are translation invariant with respect to \(R\): increasing initial log-wealth by a constant shifts terminal log-return and its conditional expectation by the same constant, while leaving its conditional variance unchanged. Motivated by this property and the terminal conditions, we seek an additive-separable candidate solution of the form
	\begin{equation}
		\label{eq:value-ansatz}
		V^*(t,R,X)=R+U^*(t,X),
		g^*(t,R,X)=R+h^*(t,X).
	\end{equation}

	The functions \(U^*\) and \(h^*\) have distinct economic interpretations. Under the equilibrium policy \(\pi^*\), \(h^*(t,X)=\mathbb{E}_t[R_T^{\pi^*}-R]\) represents the conditional expected log-return over the remaining investment horizon. In contrast, \(U^*(t,X)=V^*(t,R,X)-R\) represents the entropy-regularized mean--variance continuation value relative to current log-wealth. It accounts for the expected future log-return, the penalty for terminal log-return variance, and the entropy reward for exploration.

	Substituting \eqref{eq:value-ansatz} into the extended HJB system reduces the pointwise optimization over \(\mathcal P_L\) to a strictly concave entropy-regularized quadratic problem. The coefficient decomposition, Gibbs representation, pre-truncation Gaussian location and scale parameters, post-truncation moments, entropy, and resulting reduced PDE system are collected in Appendix~A. The unique local optimizer is therefore a Gaussian density truncated to \([0,L]\).

	The derivative \(\partial_X h^*(t,X)\) measures the sensitivity of the conditional expected future log-return to the market state. Through the return--state covariance term, it affects the location parameter of the equilibrium exploratory policy.
	
	\begin{Theorem}
		\label{thm:equilibrium-policy}
		Suppose that $V^*$ and $g^*$ are of the form \eqref{eq:value-ansatz} and satisfy the constrained extended HJB system \eqref{eq:extended-HJB}. Assume further that
		$U^*,h^*\in C^{1,2}([0,T)\times\mathbb R)\cap C([0,T]\times\mathbb R)$
		and satisfy suitable growth and integrability conditions. Then
		\[
		\pi^*(\cdot\mid t,X)
		=
		\mathcal N_{[0,L]}\left(M^*(t,X),(S^*(t,X))^2\right),
		\]
		is a constrained exploratory equilibrium policy, where \(M^*\), \(S^*\), and the corresponding post-truncation moments are given in Appendix~A.
	\end{Theorem}
	
	The proof is given in Appendix~\ref{app:proof_theorem}.

	When the position constraint is removed and the admissible action space becomes \(\mathbb R\), the truncated-Gaussian equilibrium policy reduces to an ordinary Gaussian policy:
	\(\mathcal N\left(M^*(t,X),(S^*(t,X))^2\right),\)
	where \(M^*\) and \(S^*\) are given by \eqref{eq:app-MS}. This recovers the unconstrained Gaussian exploratory equilibrium policy structure studied by \citet{DaiDongJia2023}.

	For \(\lambda>0\), the local optimizer is a randomized truncated-Gaussian policy. When \(\lambda=0\), the pointwise local problem has the unique deterministic maximizer
	\(u^0(t,x)=\Pi_{[0,L]}\left(-\frac{b(t,x)}{2a(t,x)}\right),\)
	which corresponds to the Dirac measure \(\delta_{u^0(t,x)}\) under the measure-valued relaxed-control interpretation, rather than a density in \(\mathcal P([0,L])\), where \(\Pi_{[0,L]}(z)
	:=\min\{L,\max\{0,z\}\}\) denotes the projection onto \([0,L]\). This comparison concerns the local optimization; in the general state-dependent model, \(b(t,x)\) may itself depend on \(\lambda\) through \(h^*\).

	\subsection{Gaussian mean-return specialization}
	\label{sec:gaussian-specialization}

	For the analysis and numerical experiments, we specialize the general model to the single-risky-asset Gaussian mean-return specification of \citet{Wachter2002}:
	\[
	\mu(t,X)=r+\bar\sigma X,\qquad
	\sigma(t,X)=\bar\sigma,
	\]
	with mean-reverting state process
	\[
	dX_t=b_X(t,X_t)\,dt
	+\bar\nu\left(\rho\,dB_t+\sqrt{1-\rho^2}\,d\widetilde B_t\right),
	\]
	where \(b_X(t,X)=\iota(\bar X-X)\) and \(\bar\sigma,\iota,\bar X,\bar\nu\) are positive constants. The state \(X_t\) is interpreted as a market price of risk or predictive return factor, and its mean reversion captures predictable variation in investment opportunities. The specification retains stochastic investment opportunities while remaining tractable for the analysis and experiments. Under this specification, Theorem~\ref{thm:equilibrium-policy} yields the following specialization.

	\Needspace{145pt}
	\begin{Proposition}[Gaussian mean-return model with position constraint]
		\label{prop:Gaussian_constrained_equilibrium}
		
			Suppose that the reduced system admits classical solutions
		\[
		U_L^*,h_L^*\in C^{1,2}([0,T)\times\mathbb R)\cap C([0,T]\times\mathbb R)
		\]
		to the following reduced system:
		\begin{equation}
		\label{eq:gaussian-h-pde}
		\left\{
		\begin{aligned}
			&0={}
			\partial_t h_L^*
			+\iota(\bar X-X)\partial_X h_L^*
			+\frac12\bar\nu^2\partial_{XX}h_L^*
			+r+\bar\sigma X\,\bar u_L^*
			-\frac12\bar\sigma^2 q_L^*,\\
			&h_L^*(T,X)={}0,
		\end{aligned}
		\right.
		\end{equation}
		and
		\begin{equation}
		\label{eq:gaussian-U-pde}
		\left\{
		\begin{aligned}
			&0={}
			\partial_t U_L^*
			+\iota(\bar X-X)\partial_X U_L^*
			+\frac12\bar\nu^2\partial_{XX}U_L^*
			+r-\frac{\gamma}{2}\bar\nu^2
			\left|\partial_X h_L^*\right|^2
			+H_L\!\left(X,\partial_X h_L^*\right),\\
			&U_L^*(T,X)={}0.
		\end{aligned}
		\right.
		\end{equation}
		Here
		\begin{equation}
		\label{eq:gaussian-Hamiltonian}
		H_L(X,\partial_X h_L^*)
		:=
		\lambda
		\log\int_0^L
		\exp\left\{
		\frac{1}{\lambda}
		\left[
		\left(\bar\sigma X-\gamma\rho\bar\sigma\bar\nu\partial_X h_L^*\right)u
		-\frac{1+\gamma}{2}\bar\sigma^2u^2
		\right]
		\right\}\,du,
		\end{equation}
		where \(\bar u_L^*\) and \(q_L^*\) denote the first and second moments, respectively, of the equilibrium policy \(\pi_L^*\) specified below; their explicit truncated-Gaussian formulas are given in Appendix~A. Then an exploratory equilibrium policy under the constraint \(u\in[0,L]\) is given by
		\begin{equation}
		\label{eq:gaussian-policy}
		\pi_L^*(u\mid t,X)
		=
		\frac{
			\varphi\!\left(
			\dfrac{u-M_L^*(t,X)}{S_L^*}
			\right)
		}{
			S_L^*
			\left[
			\Phi\!\left(
			\dfrac{L-M_L^*(t,X)}{S_L^*}
			\right)
			-
			\Phi\!\left(
			-\dfrac{M_L^*(t,X)}{S_L^*}
			\right)
			\right]
		}
		\mathbf 1_{\{0\le u\le L\}},
		\end{equation}
		that is,
		\[
		\pi_L^*(\cdot\mid t,X)
		=
		\mathcal{N}_{[0,L]}
		\left(
		M_L^*(t,X),
		\left(S_L^*\right)^2
		\right),
		\]
		where the pre-truncation location and squared scale parameters are
		\begin{equation}
		\label{eq:gaussian-parameters}
		M_L^*(t,X)
		=
		\frac{
			X-\gamma\rho\bar\nu\,\partial_X h_L^*(t,X)
		}{
			(1+\gamma)\bar\sigma
		},
		\qquad
		\left(S_L^*\right)^2
		=
		\frac{\lambda}{(1+\gamma)\bar\sigma^2}.
		\end{equation}
		The explicit doubly truncated-Gaussian moment formulas follow from the identities in Appendix~A; see also \citet{JohnsonKotzBalakrishnan1995}.
		Under this policy, the corresponding equilibrium value function and auxiliary expectation
		function are given by
		\begin{equation}
		\label{eq:gaussian-value-functions}
		V_L^*(t,R,X)=R+U_L^*(t,X),
		\qquad
		g_L^*(t,R,X)=R+h_L^*(t,X).
		\end{equation}
	\end{Proposition}

	Appendix~\ref{app:constrained-bs} gives the constrained Black--Scholes specialization, including its terminal distribution and exploration cost. Corollary~\ref{cor:bs-zero-exploration-limit} also shows that, as the exploration weight tends to zero, the constrained exploratory equilibrium policy in that model converges weakly to its deterministic constrained counterpart.
	
	\section{Reinforcement learning algorithm}
	
	We construct an actor--critic procedure in the truncated-Gaussian policy class identified in Section~3 \citep{SuttonBarto2011}: the actor specifies a feasible distribution of positions, while the critics approximate its value and auxiliary expectation functions. Actor--critic methods in continuous-time exploratory reinforcement learning are studied, among others, by \citet{JiaZhou2022ActorCritic}.

	Let \(t_i=i\Delta t\), \(i=0,1,\ldots,N\), with \(\Delta t=T/N\), and let the observed or simulated market data be
	\(
	\{(S_i,X_i)\}_{i=0}^N,
	\)
	where \(S_i=S_{t_i}\) and \(X_i=X_{t_i}\). Given \(u_i\in[0,L]\), the portfolio log-return is approximated by
	\begin{equation}
	\label{eq:discrete-log-return-update}
	R_{i+1}
	=
	R_i
	+
	u_i\frac{S_{i+1}-S_i}{S_i}
	+
	(1-u_i)r\Delta t
	-
	\frac12 u_i^2
	\left(\frac{S_{i+1}-S_i}{S_i}\right)^2.
	\end{equation}
	Equation~\eqref{eq:discrete-log-return-update} is the discrete counterpart of \eqref{eq:ordinary-log-return}, with the realized squared simple return approximating the quadratic-variation increment.
	
	\subsection{Truncated-Gaussian actor and function approximation}
	\label{sec:policy-parameterization}
	
	Let \((\psi,\eta)\) be the policy parameters. The equilibrium characterization in Section~3.3 implies return-translation invariance of the policy in the Gaussian mean-return specialization. Hence the actor depends on \((t,X)\), not explicitly on \(R\). We write
	\[
	\pi_{\psi,\eta}^L(\cdot\mid t,X)
	=
	\mathcal N_{[0,L]}\bigl(m_\psi(t,X),s_\eta^2\bigr).
	\]
	Its density is
	\[
	\pi_{\psi,\eta}^L(u\mid t,X)
	=
	\frac{
		\varphi\left(\frac{u-m_\psi(t,X)}{s_\eta}\right)
	}{
		s_\eta
		\left[
		\Phi\left(\beta_{\psi,\eta}(t,X)\right)
		-
		\Phi\left(\alpha_{\psi,\eta}(t,X)\right)
		\right]
	}
	\mathbf 1_{\{0\leq u\leq L\}},
	\]
	where \(\varphi\) and \(\Phi\) are the density and distribution functions of the standard normal distribution, respectively, and
	\[
	\alpha_{\psi,\eta}(t,X)=-\frac{m_\psi(t,X)}{s_\eta},
	\qquad
	\beta_{\psi,\eta}(t,X)=\frac{L-m_\psi(t,X)}{s_\eta}.
	\]
	Here \(m_\psi(t,X)\) approximates \(M_L^*(t,X)\), the pre-truncation Gaussian location. Section~3 does not imply that \(M_L^*\) belongs to a prescribed low-order polynomial family. Under the position constraint, truncated moments enter the reduced equilibrium equations. We thus use a tensor-product B-spline approximation:
	\[
	m_\psi(t,X)
	=
	\sum_{j=1}^{K_t}\sum_{k=1}^{K_x}
	\psi_{jk} B_j^t(\widetilde t)B_k^X(\widetilde X).
	\]
	The functions \(B_j^t\) and \(B_k^X\) are quadratic B-spline basis functions, \(\psi\) collects the spline coefficients, and \(\widetilde t\) and \(\widetilde X\) are normalized inputs. The theoretical pre-truncation scale \(S_L^*\) is state-independent in the Gaussian mean-return specialization, motivating the constant learned pre-truncation scale
	\[
	s_\eta=\operatorname{softplus}(\eta)+\varepsilon_s,
	\qquad \eta\in\mathbb R,
	\]
	where \(\varepsilon_s>0\) prevents numerical degeneracy near zero and the softplus map ensures positivity.
	
	Sampling is performed by inverse transformation with \(\varepsilon_i\sim U(0,1)\):
	\[
	u_i
	=
	m_\psi(t_i,X_i)
	+
	s_\eta
	\Phi^{-1}
	\left[
	\Phi(\alpha_i)
	+
	\varepsilon_i\big(\Phi(\beta_i)-\Phi(\alpha_i)\big)
	\right],
	\]
	where
	\[
	\alpha_i=-\frac{m_\psi(t_i,X_i)}{s_\eta},
	\qquad
	\beta_i=\frac{L-m_\psi(t_i,X_i)}{s_\eta}.
	\]
	Thus \(u_i\in[0,L]\).
	
	The entropy of the truncated Gaussian policy is
	\[
	H(\pi_{\psi,\eta}^L)
	=
	\log\left(s_\eta Z\right)
	+\frac12\log(2\pi e)
	+
	\frac{\alpha\varphi(\alpha)-\beta\varphi(\beta)}{2Z},
	\]
	where
	\[
	Z=\Phi(\beta)-\Phi(\alpha).
	\]
	Here \(\alpha=\alpha_{\psi,\eta}(t,X)\) and \(\beta=\beta_{\psi,\eta}(t,X)\).
	This entropy enters policy evaluation and policy update.
	The theoretical decomposition gives
	\[
	V_\Theta(t,R,X)=R+U_\Theta(t,X),
	\qquad
	g_\Theta(t,R,X)=R+h_\Theta(t,X).
	\]
	The decomposition fixes the dependence on \(R\), but leaves the reduced functions \(U\) and \(h\) unspecified. We approximate them by separate tanh feed-forward neural networks:
	\[
	U_\Theta(t,X)=(T-t)\mathcal N_V(t,X;\theta_V),
	\qquad
	h_\Theta(t,X)=(T-t)\mathcal N_g(t,X;\theta_g).
	\]
	Here \(\Theta=(\theta_V,\theta_g)\). The factor \(T-t\) gives \(V_\Theta(T,R,X)=g_\Theta(T,R,X)=R\). For a fixed policy, the critics approximate its value and auxiliary functions. At an equilibrium fixed point, \(V_\Theta\) and \(g_\Theta\) correspond to \(V^*\) and \(g^*\).
	
	\subsection{Policy evaluation}
	\label{sec:policy-evaluation}
	
	Given the current truncated-Gaussian policy \(\pi_{\psi,\eta}^{L}\), we evaluate its value and auxiliary expectation functions from sampled transitions. Let
	\(
	\{(S_{i,\ell},X_{i,\ell})\}_{i=0}^{N}, \ell=1,\ldots,M,
	\)
	be sampled market paths. At time \(t_i\), draw
	\[
	u_{i,\ell}\sim \pi_{\psi,\eta}^{L}
	(\cdot\mid t_i,X_{i,\ell}),
	\]
	and generate the transition by \eqref{eq:discrete-log-return-update}.
	
	With the policy fixed, the maximization is absent. The policy-evaluation Feynman--Kac system is
	\[
	\partial_t V^{\pi_{\psi,\eta}^{L}}
	+
	\mathcal A^{\pi_{\psi,\eta}^{L}}V^{\pi_{\psi,\eta}^{L}}
	+
	\gamma g^{\pi_{\psi,\eta}^{L}}
	\mathcal A^{\pi_{\psi,\eta}^{L}}g^{\pi_{\psi,\eta}^{L}}
	-
	\frac{\gamma}{2}
	\mathcal A^{\pi_{\psi,\eta}^{L}}
	\left(g^{\pi_{\psi,\eta}^{L}}\right)^2
	+
	\lambda H(\pi_{\psi,\eta}^{L})
	=0,
	\]
	and
	\[
	\partial_t g^{\pi_{\psi,\eta}^{L}}
	+
	\mathcal A^{\pi_{\psi,\eta}^{L}}g^{\pi_{\psi,\eta}^{L}}
	=0.
	\]
	We approximate \(V^{\pi_{\psi,\eta}^{L}}\) and \(g^{\pi_{\psi,\eta}^{L}}\) by
	\(V_\Theta\) and \(g_\Theta\), respectively. Define the time-discretized TD residuals \citep{Doya2000,JiaZhou2022} by
		\[
	\begin{aligned}
		C_{i,\ell}^{1}(\Theta;\psi,\eta)
		:={}&
		\frac{
			V_\Theta(t_{i+1},R_{i+1,\ell},X_{i+1,\ell})
			-
			V_\Theta(t_i,R_{i,\ell},X_{i,\ell})
		}{\Delta t}
		\\
		&+
		\gamma g_\Theta(t_i,R_{i,\ell},X_{i,\ell})
		\frac{
			g_\Theta(t_{i+1},R_{i+1,\ell},X_{i+1,\ell})
			-
			g_\Theta(t_i,R_{i,\ell},X_{i,\ell})
		}{\Delta t}
		\\
		&-
		\frac{\gamma}{2}
		\frac{
			g_\Theta^2(t_{i+1},R_{i+1,\ell},X_{i+1,\ell})
			-
			g_\Theta^2(t_i,R_{i,\ell},X_{i,\ell})
		}{\Delta t}
		\\
		&+
		\lambda
		H\left(
	\pi_{\psi,\eta}^{L}(\cdot\mid t_i,X_{i,\ell})
		\right).
	\end{aligned}
	\]
	and
	\[
	C_{i,\ell}^{2}(\Theta;\psi,\eta)
	:=
	\frac{
		g_\Theta(t_{i+1},R_{i+1,\ell},X_{i+1,\ell})
		-
		g_\Theta(t_i,R_{i,\ell},X_{i,\ell})
	}{\Delta t},
	\]
	respectively.
	Here
	\[
	g_\Theta^2(t,R,X)
	:=
	\left(g_\Theta(t,R,X)\right)^2.
	\]
	The fixed-policy equations give the corresponding one-step conditional-moment relations. For consecutive values \(g_i\) and \(g_{i+1}\),
	\[
	\gamma g_i(g_{i+1}-g_i)
	-\frac{\gamma}{2}(g_{i+1}^2-g_i^2)
	=
	-\frac{\gamma}{2}(g_{i+1}-g_i)^2.
	\]
	The two \(g\)-terms in \(C_{i,\ell}^{1}\) retain the quadratic-variation contribution in the continuous-time equation. The entropy integral is evaluated at the left endpoint.
	
	Define the component losses
	\[
	\mathcal L_g(\Theta;\psi,\eta)
	=
	\frac{1}{MN}
	\sum_{\ell=1}^{M}\sum_{i=0}^{N-1}
	\left(
	C_{i,\ell}^{2}(\Theta;\psi,\eta)
	\right)^2,
	\]
	and
	\[
	\mathcal L_V(\Theta;\psi,\eta)
	=
	\frac{1}{MN}
	\sum_{\ell=1}^{M}\sum_{i=0}^{N-1}
	\left(
	C_{i,\ell}^{1}(\Theta;\psi,\eta)
	\right)^2.
	\]
	The critic parameters \(\Theta=(\theta_V,\theta_g)\) are jointly updated by minimizing
	\[
	\mathcal L_{\rm critic}(\Theta;\psi,\eta)
	=
	\mathcal L_V(\Theta;\psi,\eta)
	+
	\omega\mathcal L_g(\Theta;\psi,\eta),
	\]
	where \(\omega>0\) is a weighting parameter. We use Adam \citep{KingmaBa2014} to minimize \(\mathcal L_{\rm critic}\).
	
	\subsection{Policy update}
	\label{sec:policy-update}
	
	With \(V_\Theta\) and \(g_\Theta\) fixed after policy evaluation, the actor is updated within the truncated-Gaussian family parameterized by \((\psi,\eta)\), according to the local maximization condition of the constrained extended HJB system. Its local quantity is
	\[
	\begin{aligned}
		\mathcal I(\psi,\eta;t,R,X)
		:={}&
		\left(\partial_t+\mathcal A^{\pi_{\psi,\eta}^{L}}\right)V_\Theta(t,R,X)+
		\gamma g_\Theta(t,R,X)
		\mathcal A^{\pi_{\psi,\eta}^{L}}g_\Theta(t,R,X)
		\\
		&-
		\frac{\gamma}{2}
		\mathcal A^{\pi_{\psi,\eta}^{L}}
		\left(g_\Theta\right)^2(t,R,X)+
		\lambda H\left(
	\pi_{\psi,\eta}^{L}(\cdot\mid t,X)
		\right).
	\end{aligned}
	\]
	The generator contains unknown model coefficients. We use the residual \(C_{i,\ell}^{1}(\Theta;\psi,\eta)\) from Section~\ref{sec:policy-evaluation} to form the empirical local objective
	\[
	\widehat{\mathcal I}(\psi,\eta)
	=
	\frac{1}{MN}
	\sum_{\ell=1}^{M}\sum_{i=0}^{N-1}
	C_{i,\ell}^{1}(\Theta;\psi,\eta).
	\]
	
\begingroup
\setlength{\abovedisplayskip}{10pt plus 2pt minus 2pt}
\setlength{\belowdisplayskip}{10pt plus 2pt minus 2pt}
\setlength{\belowdisplayshortskip}{10pt plus 1pt}
	For the smoothing-functional update \citep{BhatnagarPrasadPrashanth2013}, let \(d_\psi:=\dim(\psi)\), \(d:=d_\psi+1\), and
	\[
	z:=(\psi,\eta)\in\mathbb R^d.
	\]
	The spline coefficients are collected in a fixed order in \(\psi\). Independently for each sample transition, draw
	\[
	\Delta_{i,\ell}\sim \mathcal N(0,I_d).
	\]
	For \(\kappa>0\), set
	\[
	z_{i,\ell}^{\kappa}
	=
	z+\kappa \Delta_{i,\ell}.
	\]
	The perturbed parameter vector is \(z_{i,\ell}^{\kappa}=(\psi_{i,\ell}^{\kappa},\eta_{i,\ell}^{\kappa})\). We then sample the corresponding action from
	\[
	\widetilde u_{i,\ell}
	\sim
	\pi_{\psi_{i,\ell}^{\kappa},\eta_{i,\ell}^{\kappa}}^{L}
	(\cdot\mid t_i,X_{i,\ell}).
	\]
	The Gaussian perturbations are independent of the market simulation randomness. Base and perturbed transitions use the same market increment and inverse-CDF uniform draw. These common random numbers reduce variance. Generate the perturbed transition from \eqref{eq:discrete-log-return-update} with \(u_{i,\ell}\) replaced by \(\widetilde u_{i,\ell}\), and evaluate \(C_{i,\ell}^{1}(\Theta;z_{i,\ell}^{\kappa})\). Here \(C_{i,\ell}^{1}(\Theta;z)\) denotes the residual after decomposing \(z\) into its location and scale blocks. The critic functions remain fixed during the actor update. By linearity, independent perturbations may be used for the individual sample terms. For \(\Delta\sim\mathcal N(0,I_d)\), define
	\[
	\widehat{\mathcal I}_\kappa(z)
	:=
	\mathbb E_\Delta\left[\widehat{\mathcal I}(z+\kappa\Delta)\right].
	\]
	Gaussian smoothing gives
	\[
	\nabla\widehat{\mathcal I}_\kappa(z)
	=
	\frac{1}{\kappa}
	\mathbb E_\Delta
	\left[
	\bigl(\widehat{\mathcal I}(z+\kappa\Delta)-\widehat{\mathcal I}(z)\bigr)\Delta
	\right],
	\]
	The baseline subtraction leaves the expectation unchanged because \(\mathbb E[\Delta]=0\), and can reduce variance. The sample, time-discretized actor direction is
	\[
	\widehat G_z
	=
	\frac{1}{\kappa MN}
	\sum_{\ell=1}^{M}\sum_{i=0}^{N-1}
	\Delta_{i,\ell}
	\left[
	C_{i,\ell}^{1}(\Theta;\psi_{i,\ell}^{\kappa},\eta_{i,\ell}^{\kappa})
	-
	C_{i,\ell}^{1}(\Theta;\psi,\eta)
	\right].
	\]
	\(\widehat G_z\) is a Monte Carlo estimator of the Gaussian-smoothed local objective gradient, not an exact gradient of the unsmoothed objective. The actor update is
	\[
	z
	\leftarrow
	z+\alpha_{\rm actor}\widehat G_z,
	\]
	where we use Adam \citep{KingmaBa2014} for ascent. Updated policies remain in the truncated-Gaussian family supported on \([0,L]\).

\begin{algorithm}[H]
\caption{Constrained exploratory equilibrium mean--variance reinforcement learning.}
\newcommand{\LoopText}[1]{\parbox[t]{\dimexpr\linewidth-\algorithmicindent\relax}{\raggedright #1}}
\algrenewtext{If}[1]{\LoopText{\algorithmicif\ #1\ \algorithmicthen}}
\begin{algorithmic}[1]
    \Statex \textbf{Input:} market data, the risk-free rate \(r\), problem parameters \(L\), \(\gamma\), \(\lambda\), and learning parameters, including the actor and critic learning rates, \(\kappa\), and the iteration limit.
    \Statex \textbf{Initialization:} critic parameters \(\Theta_0\) and actor parameters \((\psi_0,\eta_0)\).
    \For{\(k=0,1,\ldots,K-1\)}
        \State \LoopText{Sample actions from the current truncated-Gaussian policy;}
        \State \LoopText{Generate one-step transitions using \eqref{eq:discrete-log-return-update};}
        \State \LoopText{Jointly update \(\Theta\) by minimizing \(\mathcal L_{\rm critic}=\mathcal L_V+\omega\mathcal L_g\) with Adam;}
        \State \LoopText{Set \(z=(\psi,\eta)\), draw Gaussian perturbations \(\Delta\), and form \(z^\kappa=z+\kappa\Delta\);}
        \State \LoopText{Use the smoothing-functional direction \(\widehat G_z\) from Section~\ref{sec:policy-update} and update \(z\leftarrow z+\alpha_{\rm actor}\widehat G_z\);}
        \If{the relative policy change remains below the prescribed tolerance for the required number of consecutive iterations}
            \State \algorithmicbreak;
        \EndIf
    \EndFor
    \Statex \textbf{Output:} the trained truncated-Gaussian policy, effective position, and policy variance.
\end{algorithmic}
\end{algorithm}

The procedure alternates policy evaluation and local policy improvement.
\par
\endgroup

\section{Numerical results}

\subsection{Numerical setup}

We use the Gaussian mean-return specification introduced in Section~3.3. Unless stated otherwise, the benchmark parameters are
\[
\begin{gathered}
\rho=-0.93,\quad r=0.017,\quad
\bar\sigma=0.15,\quad X_0=\bar X=0.273,\quad
\iota=0.27,\quad \bar\nu=0.065,\\
T=1,\quad \Delta t=0.004,\quad
L=1,\quad \gamma=2,\quad \lambda=0.1.
\end{gathered}
\]
All results use five random seeds: \(0\), \(1\), \(2\), \(3\), and \(4\).

The proposed method uses a \(4\times4\) quadratic tensor-product B-spline location actor with a constant softplus scale and two separately parameterized MLP critics. The actor uses 16 location coefficients, with four quadratic basis functions in normalized remaining time and four in normalized state. Each critic is a \(2\)-\(16\)-\(8\)-\(1\) network with tanh hidden layers and a linear output. The PolynomialActor--PolynomialCritic implementation is retained as a lower-computational-cost comparison baseline.

The 13 formal settings, each evaluated with five random seeds, yield 65 independent runs. Each run uses 64 simulated paths per iteration and 250 time steps, with a standard training horizon of 200 iterations. Out-of-sample evaluation is conducted using 4096 paths over 250 time steps. Common random numbers are employed in paired comparisons. We use the Adam optimizer, with actor and critic learning rates of 0.001 and 0.002, respectively, and perform four critic updates per iteration. The critic-loss weight and smoothing radius are set to \(\omega=1\) and \(\kappa=0.05\), respectively.

All reported effective policy moments are post-truncation moments, rather than the location and scale of the underlying Gaussian. We report the sample mean and standard deviation of \(R_T\) and the entropy-regularized objective \(\widehat J\). Since \(\widehat J\) is not directly comparable across exploration weights \(\lambda\), we also report the entropy-free mean--variance measure
\begingroup
\setlength{\abovedisplayskip}{13pt}
\setlength{\belowdisplayskip}{13pt}
\setlength{\abovedisplayshortskip}{0pt}
\setlength{\belowdisplayshortskip}{13pt}
\[
\widehat J_{\mathrm{MV}}
=
\mathbb E[\widehat R_T]
-
\frac{\gamma}{2}\operatorname{Var}(\widehat R_T),
\]
\endgroup
using the fixed benchmark risk-aversion coefficient \(\gamma=2\).

The stationary standard deviation of the market state is \(s_X=\bar\nu/\sqrt{2\iota}\). The policy-accuracy testing grid is \(\mathcal G=\left\{\frac{iT}{250}:i=0,\ldots,250\right\}\times\left\{\bar X-3s_X+\frac{6s_Xj}{120}:j=0,\ldots,120\right\}\), with \(|\mathcal G|=30{,}371\).
For run \(k\), let \((\bar u_k,\sigma_{\pi,k},\pi_k)\) and \((\bar u^*,\sigma_\pi^*,\pi^*)\) denote the learned and benchmark effective position, policy standard deviation, and density on \(\mathcal G\), respectively, and set \(\varepsilon=10^{-12}\). The four accuracy measures are
\begingroup
\setlength{\abovedisplayskip}{13pt}
\setlength{\belowdisplayskip}{13pt}
\setlength{\abovedisplayshortskip}{0pt}
\setlength{\belowdisplayshortskip}{13pt}
\[
\begin{gathered}
\mathrm{RE}_{\mathrm{pos},k}
=\frac1{|\mathcal G|}\sum_{(t,x)\in\mathcal G}
\frac{|\bar u_k(t,x)-\bar u^*(t,x)|}{|\bar u^*(t,x)|+\varepsilon},\quad
\mathrm{RE}_{\mathrm{std},k}
=\frac1{|\mathcal G|}\sum_{(t,x)\in\mathcal G}
\frac{|\sigma_{\pi,k}(t,x)-\sigma_\pi^*(t,x)|}{\sigma_\pi^*(t,x)+\varepsilon},\\[0.5em]
\overline{\mathrm{TV}}_k
=\frac1{|\mathcal G|}\sum_{(t,x)\in\mathcal G}
\frac12\int_0^L|\pi_k(u\mid t,x)-\pi^*(u\mid t,x)|\,du,\quad
\mathrm{RE}_{J,k}
=\frac{|\widehat J_k-\widehat J^*|}{|\widehat J^*|+\varepsilon}.
\end{gathered}
\]
\endgroup
The TV integral uses 501 equally spaced position points. Table~\ref{tab:accuracy-final} reports five-seed mean errors and sample standard deviations. In Tables~\ref{tab:position-final}--\ref{tab:gamma-final}, post-truncation effective positions and policy standard deviations are first averaged over 4096 out-of-sample paths and 250 decision times for each seed, then aggregated across the five seeds.

OpenAI Codex was used as a coding assistant to support the development and debugging of the code used in the numerical experiments. The authors reviewed the code and verified the reported numerical results.

\subsection{Accuracy against the constrained benchmark}

The constrained benchmark is constructed from the equilibrium policy characterization in Section~3.3. In \eqref{eq:gaussian-parameters}, the pre-truncation location \(M_L^*(t,X)\) is determined by the state variable \(X\) and the derivative \(\partial_X h_L^*(t,X)\), while the scale \(S_L^*\) has an explicit expression. We therefore compute \(h_L^*\) by solving the first equation in \eqref{eq:gaussian-h-pde}, and then obtain the truncated-Gaussian benchmark from \eqref{eq:gaussian-parameters}. Finite-difference methods have been used for continuous-time mean--variance portfolio problems with investment constraints \citep{WangForsyth2010}; in a related continuous-time mean--variance reinforcement-learning study, \citet{WuLi2024} obtain a reference control by finite differences. We solve this equation using an implicit backward-Euler finite-difference scheme with 500 time intervals and 401 state points on \([\bar X-6\sigma_X^{\mathrm{stat}},\bar X+6\sigma_X^{\mathrm{stat}}]\), subject to homogeneous Neumann boundary conditions. The OU drift and diffusion terms are discretized by upwind and centered differences, respectively, and the nonlinear dependence on \(\partial_X h_L^*\) is handled by damped Picard iteration. The maximum absolute residual on the computational grid is \(1.29\times10^{-8}\). The benchmark is computed independently after training and used only for ex post evaluation.

\nocite{vanstaden2018time}

The 200-iteration results in Table~\ref{tab:accuracy-comparison} come from the standard five-seed experiment in the 65-run suite. A separate set of five runs, each starting from an independent initialization, trains the proposed method for exactly 1000 iterations. Actor checkpoints are saved every 50 iterations and evaluated offline against the constrained benchmark after all five training runs are complete.

\begingroup
\setlength{\intextsep}{5pt plus 1pt minus 1pt}
\begin{table}[H]
\setlength{\abovecaptionskip}{4pt}
\renewcommand{\tablename}{Table}
\centering
\caption{Accuracy against the constrained benchmark. Lower is better.}
\label{tab:accuracy-final}
\label{tab:accuracy-comparison}
\small
\begin{tabular}{lcccc}
\toprule
Metric & \shortstack{\strut Polynomial,\\\strut 200} & \shortstack{\strut Proposed,\\\strut 200} & \shortstack{\strut Polynomial,\\\strut 1000} & \shortstack{\strut Proposed,\\\strut 1000} \\
\midrule
\(\mathrm{RE}_{\mathrm{pos}}\) & 3.719 & 3.578 & 3.621 & 3.496 (0.3761) \\
\(\mathrm{RE}_{\mathrm{std}}\) & 9.462 & 9.149 & 5.357 & 4.663 (0.1883) \\
Average TV distance & 9.183 & 8.893 & 5.713 & 5.089 (0.1965) \\
\(\mathrm{RE}_{J}\) & 8.016 & 7.562 & 2.897 & 2.233 (0.2048) \\
\bottomrule
\end{tabular}
\par\smallskip
\parbox{\textwidth}{Entries are five-seed mean errors (\%). Parenthesized values report the sample standard deviations for the proposed method at 1,000 iterations.}
\end{table}
\endgroup

\begingroup
\setlength{\intextsep}{5pt plus 1pt minus 1pt}
\begin{figure}[H]
\setlength{\abovecaptionskip}{4pt}
\setlength{\belowcaptionskip}{0pt}
\centering
\includegraphics[width=\textwidth,trim=2bp 3bp 2bp 4bp,clip]{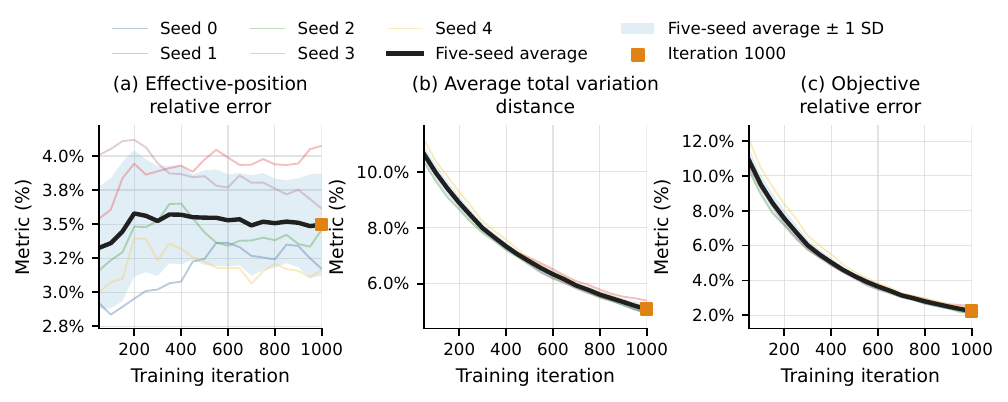}
\caption{Checkpoint diagnostics for the five independent 1000-iteration accuracy-long runs of the proposed method. The panels report effective-position relative error, average total variation distance, and objective relative error. Colored paths correspond to the five seeds, thick lines are five-seed averages, shaded bands represent one sample SD, and orange squares mark iteration 1000.}
\label{fig:accuracy-long}
\end{figure}
\endgroup

Across checkpoints, \(\mathrm{RE}_{\mathrm{std}}\), \(\overline{\mathrm{TV}}\), and \(\mathrm{RE}_{J}\) generally decline, whereas \(\mathrm{RE}_{\mathrm{pos}}\) stabilizes earlier. 
The PolynomialActor--PolynomialCritic baseline and proposed method follow the same training and evaluation protocol, with independent implementations.

At iteration 1000, the proposed method achieves lower errors on all four measures than the Polynomial baseline. The recorded end-to-end wall-clock times are \(285.6\) seconds for Polynomial and \(13{,}333.1\) seconds for the proposed method under the experimental setup. The gains in policy dispersion, distribution distance, and objective accuracy thus come at a substantially higher computational cost, while the effective-position improvement is relatively modest.

\FloatBarrier

\subsection{Effect of actor parameterization}

Although the proposed reinforcement learning framework allows different actor parameterizations, we examine whether the learned equilibrium policy is sensitive to different actor representations. In each case, the actor parameterizes the pre-truncation Gaussian location \(M_L^*(t,X)\). We compare polynomial, B-spline, radial basis function (RBF), and neural-network-based actors, together with stage-wise refinements initialized from the polynomial actor.  Table~\ref{tab:actor-representation} reports the results over the common seeds \(0,1,2\).

\begingroup
\setlength{\intextsep}{5pt plus 1pt minus 1pt}
\begin{table}[H]
\setlength{\abovecaptionskip}{4pt}
\renewcommand{\tablename}{Table}
\centering
\caption{Comparison of actor parameterizations.}
\label{tab:actor-representation}
\small
\setlength{\tabcolsep}{5pt}
\begin{tabular*}{0.96\textwidth}{@{\extracolsep{\fill}}lrrrc@{}}
\toprule
Actor parameterization & \(\mathrm{RE}_{\mathrm{pos}}\) & \(\mathrm{RE}_{\mathrm{std}}\) & \(\mathrm{RE}_{J}\) & Runtime (s/seed) \\
\midrule
Polynomial & \(3.4531\%\) & \(9.3735\%\) & \(7.8302\%\) & 10.06 \\
B-spline & \(3.4590\%\) & \(9.0722\%\) & \(7.3916\%\) & 468.19 \\
RBF & \(3.4035\%\) & \(8.9165\%\) & \(7.0546\%\) & 91.56 \\
Neural network & \(6.1952\%\) & \(10.5112\%\) & \(10.6975\%\) & \textemdash \\
Polynomial \(\rightarrow\) B-spline & \(3.6797\%\) & \(9.3413\%\) & \(7.8887\%\) & 147.87 \\
Polynomial \(\rightarrow\) RBF & \(3.6317\%\) & \(9.2995\%\) & \(7.8049\%\) & 62.12 \\
Polynomial \(\rightarrow\) neural network & \(4.0321\%\) & \(10.1495\%\) & \(9.2203\%\) & \textemdash \\
\bottomrule
\end{tabular*}
\par\smallskip
\parbox{0.96\textwidth}{\textit{Note.} ``\textemdash'' indicates unavailable timing data.}
\end{table}
\endgroup

The results show that the polynomial, B-spline, and RBF actors yield similar effective-position errors, with the RBF specification recording the smallest values of the three reported errors. The directly trained neural-network actor has larger errors, while polynomial initialization reduces \(\mathrm{RE}_{\mathrm{pos}}\) from \(6.1952\%\) to \(4.0321\%\) and also lowers \(\mathrm{RE}_{\mathrm{std}}\) and \(\mathrm{RE}_{J}\). We also observe that the stage-wise B-spline and RBF refinements do not reduce the errors relative to their direct counterparts in this experiment. Neural-network-based actors provide greater representational flexibility.

For the complete actor--critic implementations, the polynomial method has the shortest recorded runtime (10.06 s/seed), running approximately 46.5 times as fast as direct B-spline training and 9.1 times as fast as direct RBF training. Polynomial initialization also reduces the recorded runtime of B-spline and RBF training by approximately \mbox{68.4\% and 32.2\%, respectively.}

\FloatBarrier

\subsection{Effect of the position upper bound}

We next vary
\[
L\in\{0.5,1,1.5,2,5\},
\]
while keeping \(\gamma=2\) and \(\lambda=0.1\).

\begingroup
\setlength{\intextsep}{5pt plus 1pt minus 1pt}
\begin{table}[H]
\setlength{\abovecaptionskip}{4pt}
\centering
\caption{Performance under different position upper bounds. Entries are five-seed averages with sample SDs in parentheses.}
\label{tab:position-final}
\small
\begin{tabular*}{0.860908503\textwidth}{@{\extracolsep{\fill}}ccccc@{}}
\toprule
\(L\) & \(\widehat J\) & \(\widehat{\mathbb E}[R_T]\) & \(\widehat{\operatorname{Std}}(R_T)\) & Average effective position \\
\midrule
0.5 & \(-0.045594\;(0.000049)\) & \(0.026620\;(0.000028)\) & \(0.043836\;(0.000089)\) & \(0.268126\;(0.000726)\) \\
1.0 & \( 0.024117\;(0.000127)\) & \(0.033737\;(0.000103)\) & \(0.083539\;(0.000401)\) & \(0.514956\;(0.003180)\) \\
1.5 & \( 0.054066\;(0.000429)\) & \(0.036965\;(0.000116)\) & \(0.107295\;(0.000564)\) & \(0.659078\;(0.004007)\) \\
2.0 & \( 0.060802\;(0.000746)\) & \(0.037385\;(0.000108)\) & \(0.112489\;(0.000726)\) & \(0.687484\;(0.004339)\) \\
5.0 & \( 0.061211\;(0.000806)\) & \(0.037403\;(0.000108)\) & \(0.112800\;(0.000768)\) & \(0.689038\;(0.004478)\) \\
\bottomrule
\end{tabular*}
\end{table}
\endgroup

\begingroup
\setlength{\intextsep}{5pt plus 1pt minus 1pt}
\begin{figure}[!htbp]
\setlength{\abovecaptionskip}{4pt}
\setlength{\belowcaptionskip}{0pt}
\centering
\includegraphics[width=\textwidth]{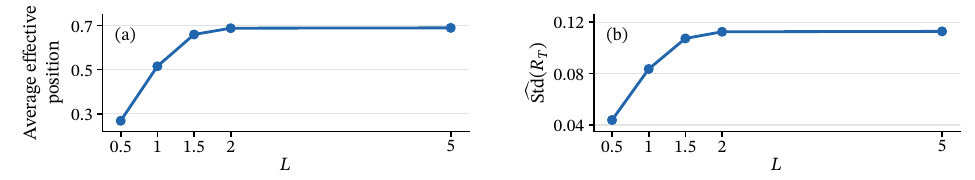}
\caption{Effect of the position upper bound on the average effective position (a) and terminal return standard deviation (b).}
\label{fig:position-upper-bound}
\end{figure}
\endgroup

In this five-seed experiment, relaxing the position upper bound increases the post-truncation average effective position from \(0.268\) at \(L=0.5\) to \(0.687\) at \(L=2\), with the terminal mean, terminal standard deviation, and \(\widehat J\) increasing over the same range (Table~\ref{tab:position-final} and Fig.~\ref{fig:position-upper-bound}). {\color{black}Economically, this distinguishes a restrictive position limit from a relatively loose one: initially, a larger \(L\) expands feasible risky exposure and is accompanied by higher terminal return and risk. The changes attenuate beyond \(L=2\): relative to their \(L=5\) means, the four indicators increase by only \(0.05\%\)--\(0.67\%\) as \(L\) rises from \(2\) to \(5\). Thus, under the current parameterization, the learned policy makes little use of the additional capacity once the upper bound is relatively loose, which is consistent with a preference for finite risky exposure under the mean--variance objective.

The constant-coefficient Black--Scholes specialization in Appendix~\ref{app:constrained-bs} illustrates one such mechanism: absent an upper bound, its pre-truncation location is \(M_{\mathrm{BS}}=(\mu-r)/[(1+\gamma)\sigma^2]\), which is finite because of the risk penalty.} In the general state-dependent model, however, \(M_L^*\) also depends on the constraint through the auxiliary function \(h_L^*\); these results therefore neither establish that \(L=2\) is generally optimal nor identify it with an unconstrained solution.

\FloatBarrier

\subsection{Effect of the exploration weight}

We fix \(L=1\) and \(\gamma=2\), and consider
\[
\lambda\in\{0.01,0.05,0.1,0.2,0.5\}.
\]
The theoretical pre-truncation scale satisfies
\[
S^*=\sqrt{\frac{\lambda}{(1+\gamma)\bar\sigma^2}},
\qquad
\frac{S^*}{\sqrt{\lambda}}=3.8490018,
\]
so it grows exactly in proportion to \(\sqrt{\lambda}\). The effective dispersion of a truncated policy, however, need not obey this relation.

\begingroup
\setlength{\intextsep}{5pt plus 1pt minus 1pt}
\begin{figure}[!htbp]
\setlength{\abovecaptionskip}{4pt}
\setlength{\belowcaptionskip}{0pt}
\centering
\includegraphics[width=0.90\textwidth]{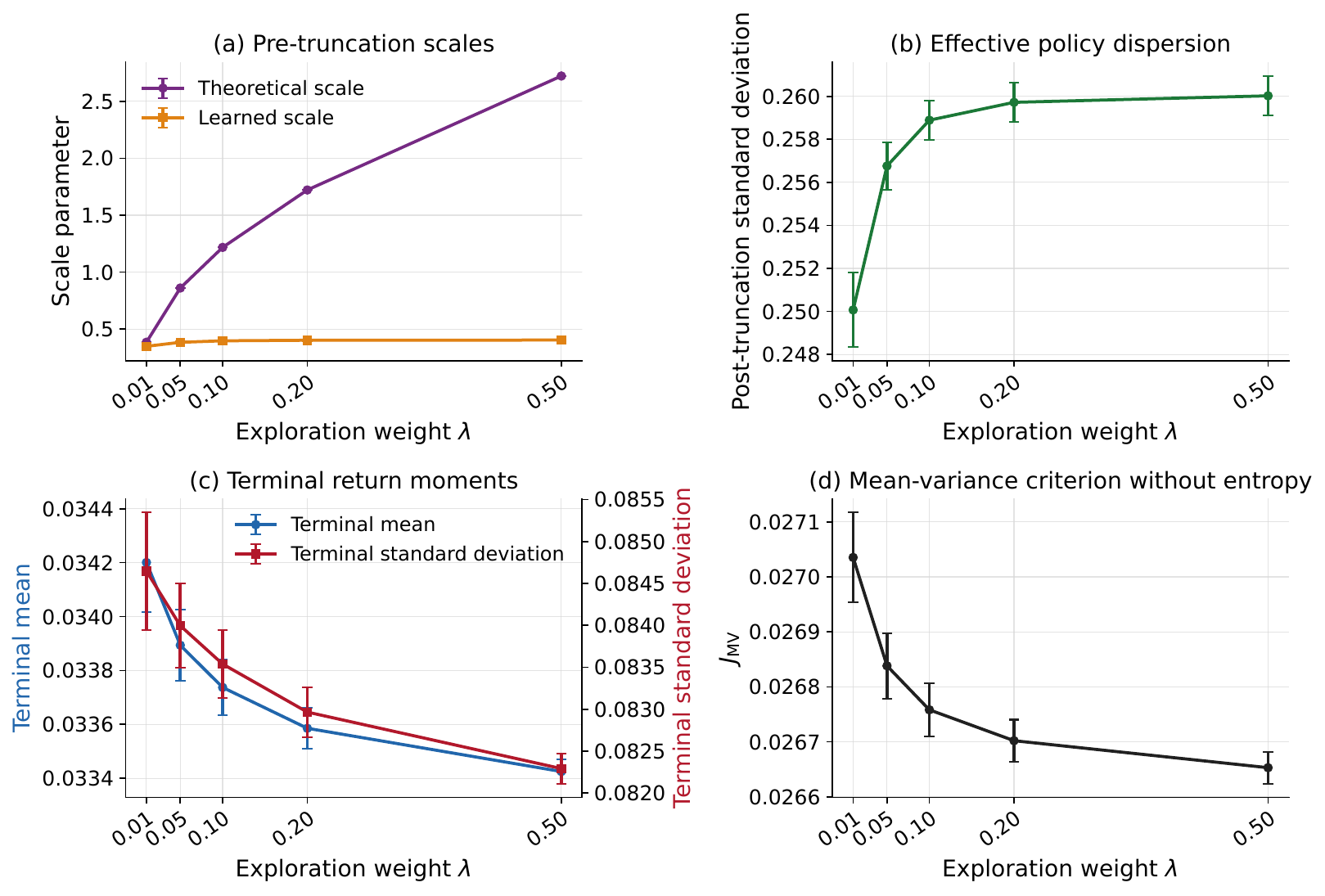}
\caption{Results for the proposed method across exploration weights. Error bars denote sample standard deviations across five seeds.}
\label{fig:lambda-effect}
\end{figure}
\endgroup

The learned pre-truncation scale rises from \(0.3488\) to \(0.4037\) over the full \(\lambda\) range, a \(15.74\%\) increase, whereas the theoretical scale rises from \(0.3849\) to \(2.7217\). Thus the learned scales increase here but do not track the theoretical \(\sqrt{\lambda}\) growth. The learned post-truncation standard deviation increases from \(0.2501\) to \(0.2600\), or \(3.98\%\), with successively smaller increments. This saturation is compatible with the bounded support: increasing \(\lambda\) raises the theoretical pre-truncation scale, whereas the realized positions remain in \([0,L]\). Across the reported settings, the four indicators decrease by \(1.41\%\)--\(4.34\%\), with the largest decline occurring in the average effective position. Since the entropy weight varies with \(\lambda\), the entropy-inclusive objective \(\widehat J\) is not directly comparable across exploration weights. We therefore use the common-\(\gamma=2\), entropy-free criterion \(J_{\mathrm{MV}}\) to assess economic performance.

\begingroup
\setlength{\intextsep}{5pt plus 1pt minus 1pt}
\begin{table}[H]
\setlength{\abovecaptionskip}{4pt}
\centering
\caption{Effect of the exploration parameter. Entries are five-seed averages with sample SDs in parentheses. The criterion \(J_{\mathrm{MV}}\) excludes entropy and uses the common value \(\gamma=2\).}
\label{tab:lambda-final}
\small
\begin{tabular*}{\textwidth}{@{\extracolsep{\fill}}cccccc@{}}
\toprule
\(\lambda\) & Effective policy std. & Average effective position & \(\widehat{\mathbb E}[R_T]\) & \(\widehat{\operatorname{Std}}(R_T)\) & \(J_{\mathrm{MV}}\) \\
\midrule
0.01 & \(0.250070\;(0.001732)\) & \(0.527720\;(0.005686)\) & \(0.034201\;(0.000185)\) & \(0.084646\;(0.000698)\) & \(0.027035\;(0.000082)\) \\
0.05 & \(0.256762\;(0.001100)\) & \(0.519515\;(0.004063)\) & \(0.033894\;(0.000132)\) & \(0.083996\;(0.000503)\) & \(0.026838\;(0.000059)\) \\
0.10 & \(0.258890\;(0.000917)\) & \(0.514956\;(0.003180)\) & \(0.033737\;(0.000103)\) & \(0.083539\;(0.000401)\) & \(0.026758\;(0.000048)\) \\
0.20 & \(0.259720\;(0.000910)\) & \(0.510148\;(0.002314)\) & \(0.033586\;(0.000075)\) & \(0.082966\;(0.000297)\) & \(0.026702\;(0.000038)\) \\
0.50 & \(0.260023\;(0.000921)\) & \(0.504827\;(0.001369)\) & \(0.033425\;(0.000045)\) & \(0.082293\;(0.000180)\) & \(0.026653\;(0.000029)\) \\
\bottomrule
\end{tabular*}
\end{table}
\endgroup

\FloatBarrier

\subsection{Effect of risk aversion}

We fix \(L=1\) and \(\lambda=0.1\), and vary
\[
\gamma\in\{1,2,5,10\}.
\]
The theoretical pre-truncation scale satisfies
\[
S^*=\sqrt{\frac{\lambda}{(1+\gamma)\bar\sigma^2}},
\qquad
S^*\sqrt{1+\gamma}=2.1081851.
\]
Therefore, the theoretical scale decreases exactly at the rate of \(1/\sqrt{1+\gamma}\).

\begingroup
\setlength{\intextsep}{5pt plus 1pt minus 1pt}
\begin{table}[H]
\setlength{\abovecaptionskip}{4pt}
\renewcommand{\tablename}{Table}
\centering
\caption{Effect of the risk-aversion coefficient. Entries report averages over five random seeds, with sample standard deviations in parentheses.}
\label{tab:gamma-final}
\small
\begin{tabular*}{\textwidth}{@{\extracolsep{\fill}}ccccc@{}}
\toprule
\(\gamma\) & Average effective position & Effective policy std. & \(\widehat{\mathbb E}[R_T]\) & \(\widehat{\operatorname{Std}}(R_T)\) \\
\midrule
1  & \(0.516333\;(0.003142)\) & \(0.258902\;(0.000921)\) & \(0.033783\;(0.000102)\) & \(0.083716\;(0.000396)\) \\
2  & \(0.514956\;(0.003180)\) & \(0.258890\;(0.000917)\) & \(0.033737\;(0.000103)\) & \(0.083539\;(0.000401)\) \\
5  & \(0.510687\;(0.003321)\) & \(0.258796\;(0.000904)\) & \(0.033595\;(0.000107)\) & \(0.082988\;(0.000418)\) \\
10 & \(0.503540\;(0.003452)\) & \(0.258383\;(0.000908)\) & \(0.033359\;(0.000111)\) & \(0.082051\;(0.000433)\) \\
\bottomrule
\end{tabular*}
\end{table}
\endgroup

\begingroup
\setlength{\intextsep}{5pt plus 1pt minus 1pt}
\begin{figure}[!htbp]
\setlength{\abovecaptionskip}{4pt}
\setlength{\belowcaptionskip}{0pt}
\centering
\includegraphics[width=\textwidth]{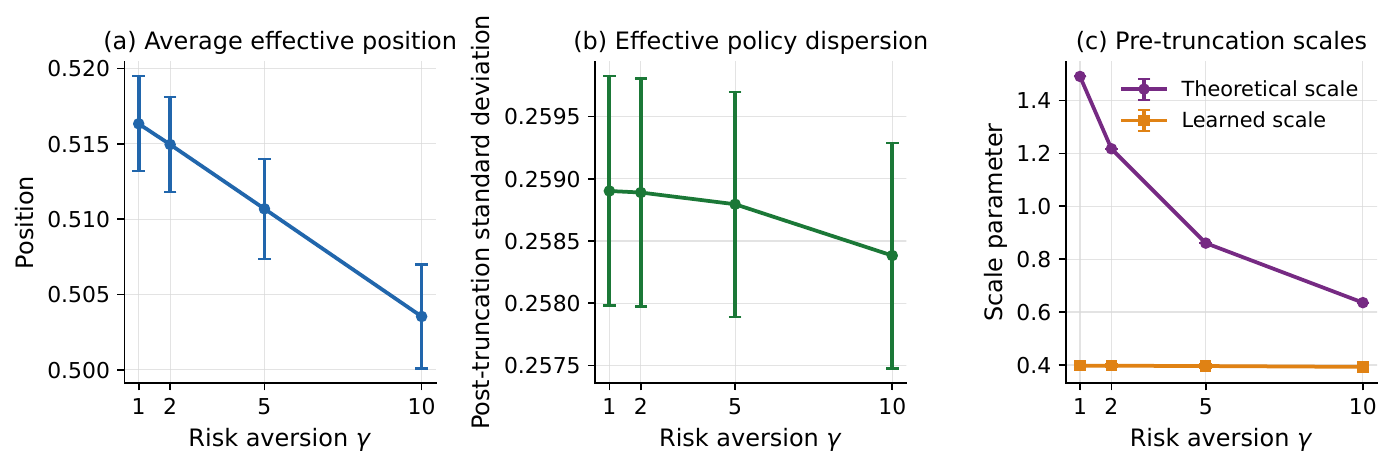}
\caption{Results for the proposed method across risk-aversion levels. The pre-truncation scale panel compares the theoretical and learned scales, while policy dispersion is measured by the post-truncation standard deviation. Error bars represent the sample standard deviations across five random seeds.}
\label{fig:gamma-effect}
\end{figure}
\endgroup

In this experiment, as \(\gamma\) increases from \(1\) to \(10\), the average effective position, mean terminal return, and standard deviation of terminal return all decrease, with reductions ranging from \(1.26\%\) to \(2.48\%\). By contrast, the effective policy standard deviation decreases by only \(0.20\%\).

The learned pre-truncation scale decreases from \(0.3975\) to \(0.3928\), whereas the theoretical scale decreases from \(1.4907\) to \(0.6356\). Thus, the theoretical \(1/\sqrt{1+\gamma}\) relationship is not reflected in either the learned scale or the post-truncation effective policy standard deviation. The relatively small changes in these effective measures do not imply that the risk-aversion coefficient has no effect.

\FloatBarrier

\subsection{Fixed-policy sensitivity to noisy state observations}

For a standard-normal disturbance \(Z\), the actor observes
\[
X^{\mathrm{obs}}=X^{\mathrm{true}}+\delta_X Z,
\qquad
\delta_X\in\{0,0.01,0.03,0.05,0.10\}.
\]
The true state drives the market and wealth dynamics. The policy uses the noisy observation \(X^{\mathrm{obs}}\) to select the investment position, while wealth evolves according to the true market path and the realized position. The theoretical benchmark is evaluated offline using only the true state \(X^{\mathrm{true}}\). For each seed--noise pair, we use 4096 test paths and 250 time steps.

\begingroup
\setlength{\intextsep}{5pt plus 1pt minus 1pt}
\begin{table}[H]
\setlength{\abovecaptionskip}{4pt}
\renewcommand{\tablename}{Table}
\centering
\caption{Fixed-policy performance under noisy state observations at test time. Entries are averages over five random seeds.}
\label{tab:noise-final}
\small
\begin{tabular*}{\textwidth}{@{\extracolsep{\fill}}ccccccc@{}}
\toprule
\(\delta_X\) & \(\widehat J\) & Relative \(\widehat J\) change & \(\mathrm{RE}_{\mathrm{pos}}\) & \(\mathrm{RE}_{\mathrm{std}}\) & TV distance & Mean absolute position distortion \\
\midrule
0.00 & 0.02550699 & \(0\%\)        & \(3.4961\%\) & \(4.6633\%\) & \(5.0893\%\) & \(0\%\) \\
0.01 & 0.02550706 & \(+0.00027\%\) & \(3.4959\%\) & \(4.6633\%\) & \(5.0896\%\) & \(0.0169\%\) \\
0.03 & 0.02550821 & \(+0.00478\%\) & \(3.4925\%\) & \(4.6627\%\) & \(5.0906\%\) & \(0.0508\%\) \\
0.05 & 0.02551073 & \(+0.01467\%\) & \(3.4848\%\) & \(4.6617\%\) & \(5.0922\%\) & \(0.0861\%\) \\
0.10 & 0.02552165 & \(+0.05746\%\) & \(3.4523\%\) & \(4.6575\%\) & \(5.0969\%\) & \(0.1919\%\) \\
\bottomrule
\end{tabular*}
\end{table}
\endgroup
\FloatBarrier

At \(\delta_X=0.10\), the objective value is only \(0.05746\%\) above the no-noise baseline, the total variation distance increases by only \(0.0076\) percentage points, and the mean absolute effective-position distortion is \(0.1919\%\); both relative errors decrease by less than \(0.05\) percentage points.

Overall, under the present fixed-policy testing protocol and over the examined noise range, economic performance and policy-approximation errors remain largely unchanged.

\FloatBarrier

\section{Conclusion}

The bounded position set \([0,L]\) changes the exploratory equilibrium policy itself rather than only restricting the sampled actions. For the mean--variance criterion considered here, the constrained extended HJB system yields a truncated-Gaussian local optimizer. Its effective position and dispersion generally differ from the location and scale parameters of the underlying Gaussian distribution. Under the assumed regularity of the extended HJB system, we derive the associated equilibrium strategy, verify the equilibrium condition, and exploit this structure to construct an actor--critic algorithm with admissible bounded actions.

In the Gaussian mean-return experiment, the proposed method is evaluated against an independently computed constrained equilibrium benchmark. The learned policy has small errors in effective position, policy dispersion, and objective value relative to the benchmark. Relative to the PolynomialActor--PolynomialCritic baseline, the spline actor and neural-network critics improve approximation accuracy at a higher computational cost. The position-bound experiment also indicates that relaxing the bound mainly affects risky exposure when the constraint is restrictive, whereas the effect is limited once the bound is sufficiently large. The actor-parameterization comparison shows similar accuracy for the polynomial, B-spline, and RBF representations, while the directly trained neural-network actor is less accurate in the present low-dimensional setting. Polynomial initialization improves the neural-network result.

\begingroup
	\appendix

	\renewcommand{\thesection}{Appendix \Alph{section}.}
	\section{Reduced HJB system and truncated-Gaussian equilibrium policy}
	\label{app:reduced_pde}
	\renewcommand{\thesection}{\Alph{section}}

	Using the generators introduced in Section~2.2 and substituting \(V^*=R+U^*\) and \(g^*=R+h^*\) into \eqref{eq:extended-HJB}, the key quadratic-variation identity is
	\begin{equation}
		\label{eq:app-Aug2-compact}
		\mathcal A^u(g^*)^2
		=
		2g^*\mathcal A^u g^*
		+\sigma^2u^2
		+2\rho\nu\sigma u\,\partial_xh^*
		+\nu^2(\partial_xh^*)^2.
	\end{equation}
	For the additive-separable candidate, the generator applied to the value function is
	\[
	\begin{aligned}
		\mathcal A^uV^*
		={}&r+\bigl(\mu(t,x)-r\bigr)u-\frac{1}{2}\sigma^2(t,x)u^2
		+b_X(t,x)\partial_xU^*(t,x)
		+\frac{1}{2}\nu^2(t,x)\partial_{xx}U^*(t,x).
	\end{aligned}
	\]
	Substituting \eqref{eq:app-Aug2-compact} into the mean--variance correction in the extended HJB equation cancels the common term involving \(2g^*\mathcal A^ug^*\). Define
	\[
	G^u:=\mathcal A^uV^*+\gamma g^*\mathcal A^ug^*
	-\frac{\gamma}{2}\mathcal A^u(g^*)^2.
	\]
	Collecting powers of \(u\) in \(G^u\) gives
	\[
	G^u(t,x)=a(t,x)u^2+b(t,x)u+c(t,x),
	\]
	where
	\begin{equation}
		\label{eq:app-abc}
		\left\{
		\begin{aligned}
			a(t,x)&=-\frac{1+\gamma}{2}\sigma^2(t,x),\\
			b(t,x)&=\mu(t,x)-r-\gamma\rho\nu(t,x)\sigma(t,x)\partial_xh^*(t,x),\\
			c(t,x)&=r+b_X(t,x)\partial_xU^*(t,x)+\frac{1}{2}\nu^2(t,x)\partial_{xx}U^*(t,x)
			-\frac{\gamma}{2}\nu^2(t,x)\bigl(\partial_xh^*(t,x)\bigr)^2.
		\end{aligned}
		\right.
	\end{equation}
	The coefficients \(a(t,x)\) and \(b(t,x)\), together with \(\lambda\), determine the pre-truncation Gaussian parameters. The term \(c(t,x)\) is independent of \(u\), so it does not affect the density optimizer but remains in the reduced HJB equation. Since \(\pi\) is a normalized density, the local optimization over \(\pi\) reduces to
	\[
	\sup_{\pi\in\mathcal P_L}\biggl\{
	\int_0^L\bigl[a(t,x)u^2+b(t,x)u\bigr]\pi(u)\,du-\lambda\int_0^L\pi(u)\log\pi(u)\,du
	\biggr\}.
	\]
	Under the constraint \(\int_0^L\pi(u)\,du=1\), the Lagrangian is
	\[
	\mathcal L(\pi,\eta)
	={}\int_0^L\bigl[a(t,x)u^2+b(t,x)u\bigr]\pi(u)\,du
	-\lambda\int_0^L\pi(u)\log\pi(u)\,du-\eta\left(\int_0^L\pi(u)\,du-1\right),
	\]
	where \(\eta\) is the Lagrange multiplier. The first-order variational condition is
	\[
	a(t,x)u^2+b(t,x)u-\lambda\bigl[\log\pi(u)+1\bigr]-\eta=0.
	\]
	\textcolor{black}{
	For \(\lambda>0\), strict concavity ensures a unique optimizer. Solving the first-order condition gives an optimal density proportional to
	\[
	\exp\left\{\lambda^{-1}\left[a(t,x)u^2+b(t,x)u\right]\right\},
	\]
	where the proportionality constant is determined by the normalization condition \(\int_0^L\pi^*(u\mid t,x)\,du=1\).} The resulting normalized density is given by
	\begin{equation}
		\label{eq:app-pi-star-exp}
		\pi^*(u|t,x)
		=
		\frac{\exp\!\left\{\lambda^{-1}\left[a(t,x)u^2+b(t,x)u\right]\right\}}
		{\displaystyle\int_0^L\exp\!\left\{\lambda^{-1}\left[a(t,x)y^2+b(t,x)y\right]\right\}\,dy},
		\qquad 0\le u\le L.
	\end{equation}
	Comparing the quadratic exponent in \eqref{eq:app-pi-star-exp} with a Gaussian kernel gives the pre-truncation location and squared scale parameters
	\begin{equation}
		\label{eq:app-MS}
		\begin{aligned}
		M^*(t,x)&=-\frac{b(t,x)}{2a(t,x)}
		=\frac{\mu(t,x)-r-\gamma\rho\nu(t,x)\sigma(t,x)\partial_xh^*(t,x)}{(1+\gamma)\sigma^2(t,x)},\\
		\bigl(S^*(t,x)\bigr)^2&=-\frac{\lambda}{2a(t,x)}
		=\frac{\lambda}{(1+\gamma)\sigma^2(t,x)}.
		\end{aligned}
	\end{equation}
	Define
	\[
	\alpha^*(t,x)=-\frac{M^*(t,x)}{S^*(t,x)},
	\qquad
	\beta^*(t,x)=\frac{L-M^*(t,x)}{S^*(t,x)}.
	\]
	Normalizing the Gaussian kernel on \([0,L]\) gives the truncated-Gaussian density
	\begin{equation}
		\label{eq:app-pi-star-TN}
		\pi^*(u|t,x)
		=
		\frac{\varphi\!\left(\dfrac{u-M^*(t,x)}{S^*(t,x)}\right)}
		{S^*(t,x)\left[\Phi\bigl(\beta^*(t,x)\bigr)-\Phi\bigl(\alpha^*(t,x)\bigr)\right]}
		\mathbf 1_{\{0\le u\le L\}},
	\end{equation}
	Here \(\varphi\) and \(\Phi\) denote the standard normal density and distribution functions, respectively, and \(M^*\) and \(S^*\) are the pre-truncation location and scale parameters. Let
	\[
	\begin{aligned}
	\bar u^*(t,x)&=\int_0^L u\pi^*(u|t,x)\,du,
	\qquad q^*(t,x)=\int_0^L u^2\pi^*(u|t,x)\,du,\\
	Z^*(t,x)&=\Phi\bigl(\beta^*(t,x)\bigr)-\Phi\bigl(\alpha^*(t,x)\bigr).
	\end{aligned}
	\]
	Their closed-form expressions are
	\begin{equation}
		\label{eq:app-first-moment}
		\bar u^*(t,x)=M^*(t,x)+S^*(t,x)
		\frac{\varphi\bigl(\alpha^*(t,x)\bigr)-\varphi\bigl(\beta^*(t,x)\bigr)}{Z^*(t,x)},
	\end{equation}
	and
	\begin{equation}
		\label{eq:app-second-moment}
		\begin{aligned}
		q^*(t,x)={}&\bigl(M^*(t,x)\bigr)^2
		+2M^*(t,x)S^*(t,x)
		\frac{\varphi\bigl(\alpha^*(t,x)\bigr)-\varphi\bigl(\beta^*(t,x)\bigr)}{Z^*(t,x)}\\
		&+\bigl(S^*(t,x)\bigr)^2\left[1+
		\frac{\alpha^*(t,x)\varphi\bigl(\alpha^*(t,x)\bigr)-\beta^*(t,x)\varphi\bigl(\beta^*(t,x)\bigr)}{Z^*(t,x)}\right].
		\end{aligned}
	\end{equation}
	Its entropy is
	\begin{equation}
		\label{eq:app-entropy-TN}
		H(\pi^*)=\log\left(S^*(t,x)Z^*(t,x)\right)+\frac{1}{2}\log(2\pi e)
		+\frac{\alpha^*(t,x)\varphi\bigl(\alpha^*(t,x)\bigr)-\beta^*(t,x)\varphi\bigl(\beta^*(t,x)\bigr)}{2Z^*(t,x)}.
	\end{equation}

	Substituting \(g^*=R+h^*\) and \(V^*=R+U^*\) into \eqref{eq:extended-HJB} and using the identities above yields the reduced system:
	\begin{equation}
		\label{eq:app-h-pde}
		\left\{
		\begin{aligned}
			0={}&
			\partial_t h^*(t,x)
			+r
			+\bigl(\mu(t,x)-r\bigr)\bar u^*(t,x)
			-\frac{1}{2}\sigma^2(t,x)q^*(t,x)\\
			&+b_X(t,x)\partial_xh^*(t,x)
			+\frac{1}{2}\nu^2(t,x)\partial_{xx}h^*(t,x),\\[0.6em]
			0={}&
			\partial_t U^*(t,x)
			+r
			+b_X(t,x)\partial_xU^*(t,x)
			+\frac{1}{2}\nu^2(t,x)\partial_{xx}U^*(t,x)
			-\frac{\gamma}{2}\nu^2(t,x)\bigl(\partial_xh^*(t,x)\bigr)^2\\
			&-\frac{1+\gamma}{2}\sigma^2(t,x)q^*(t,x)
			+
			\left[
			\mu(t,x)-r
			-\gamma\rho\nu(t,x)\sigma(t,x)\partial_xh^*(t,x)
			\right]\bar u^*(t,x)\\
			&+\lambda H(\pi^*),\\[0.6em]
			&\hspace{-1.8em}h^*(T,x)={}0,\qquad U^*(T,x)=0.
		\end{aligned}
		\right.
	\end{equation}
	
	\renewcommand{\thesection}{Appendix \Alph{section}.}
	\section{Proof of Theorem~\ref{thm:equilibrium-policy}}
	\renewcommand{\thesection}{\Alph{section}}
	\makeatletter\protected@edef\@currentlabel{\thesection}\makeatother
	\label{app:proof_theorem}
	
	\begin{proof}
		For any $\pi\in\mathcal P_L$, define the constrained Hamiltonian by
		\[
		\mathcal H_L(t,R,x;\pi,V^*,g^*)
		:=
		\mathcal A^\pi V^*(t,R,x)
		+\gamma g^*(t,R,x)\mathcal A^\pi g^*(t,R,x)
		-\frac{\gamma}{2}\mathcal A^\pi (g^*)^2(t,R,x)
		+\lambda H(\pi).
		\]
		Fix \(t\in[0,T)\), an initial state \((R,x)\), and an admissible local perturbation \(v\in\mathcal P_L\) with finite entropy. 
		Let \(R^*\) and \(R^{h,v}\) denote the log-wealth processes generated by \(\pi^*\) and \(\pi^{h,v}\), respectively. By the definitions and the Feynman--Kac representation, \(V^*(t, R, x) = J(t, R, x; \pi^*)\) and \(g^*(t, R, x) = \mathbb{E}_{t}[R_T^*]\).
		
		Set \(Y_s^{h,v}:=(R_s^{h,v},X_s)\). Since \(\pi^{h,v}=\pi^*\) on \([t+h,T]\), the tower property and conditional-variance decomposition give
		\[
		\begin{aligned}
			J(t,R,x;\pi^{h,v})
			=&\,
			\mathbb E_t
			\left[
			V^*(t+h,Y_{t+h}^{h,v})
			+
			\lambda\int_t^{t+h}H(v)\,ds
			\right]
			\\
			&\,
			-
			\frac{\gamma}{2}
			\operatorname{Var}_t
			\left(
			g^*(t+h,Y_{t+h}^{h,v})
			\right).
		\end{aligned}
		\]
		
		Itô's formula under \(v\) yields
		\[
		\mathbb E_t
		\left[
			V^*(t+h,Y_{t+h}^{h,v})
		\right]
		-
		V^*(t,R,x)
		=
		\mathbb E_t
		\int_t^{t+h}
			\left(\partial_s V^*+\mathcal A^v V^*\right)(s,Y_s^{h,v})\,ds .
		\]
		Applying Itô's formula to \(g^*\) and \((g^*)^2\) gives the short-time variance identity
		\[
		\begin{aligned}
			&\operatorname{Var}_t
			\left(
			g^*(t+h,Y_{t+h}^{h,v})
			\right)
			\\
			&\quad =
			\mathbb E_t
			\int_t^{t+h}
			\left[
			\mathcal A^v(g^*)^2
			-
			2g^*\mathcal A^v g^*
			\right](s,Y_s^{h,v})\,ds
			+
			o(h).
		\end{aligned}
		\]
		Combining the previous three displays yields
		\[
		\begin{aligned}
			J(t,R,x;\pi^{h,v})-V^*(t,R,x)
			=&\,
			\mathbb E_t
			\int_t^{t+h}
			\Big[
			\partial_s V^*
			+
			\mathcal A^v V^*
			+
			\gamma g^*\mathcal A^v g^*
			\\
			&\qquad\qquad
			-
			\frac{\gamma}{2}\mathcal A^v(g^*)^2
			+
			\lambda H(v)
			\Big](s,R_s^{h,v},X_s)\,ds
			+
			o(h)
			\\
			=&\,
			\mathbb E_t
			\int_t^{t+h}
			\Big[
			\partial_s V^*
			+
			\mathcal H_L(s,R_s^{h,v},X_s;v,V^*,g^*)
			\Big]\,ds
			+
			o(h).
		\end{aligned}
		\]
		Using the HJB equality under \(\pi^*\), the preceding identities give
		\[
		\begin{aligned}
			J(t,R,x;\pi^*)-J(t,R,x;\pi^{h,v})
			=
			\mathbb E_t
			\int_t^{t+h}
			\Big[
			&
			\mathcal H_L(s,R_s^{h,v},X_s;\pi^*,V^*,g^*)
			\\
			&
			-
			\mathcal H_L(s,R_s^{h,v},X_s;v,V^*,g^*)
			\Big]\,ds
			+
			o(h).
		\end{aligned}
		\]
		Dividing by \(h\) and letting \(h\downarrow0\), by the regularity assumptions and the pointwise maximization property of \(\pi^*\) established in Appendix A, we obtain
		\[
		\begin{aligned}
			\liminf_{h\downarrow0}
			\frac{
				J(t,R,x;\pi^*)-J(t,R,x;\pi^{h,v})
			}{h}
			&=
			\mathcal H_L(t,R,x;\pi^*,V^*,g^*)
			-
			\mathcal H_L(t,R,x;v,V^*,g^*)
			\\
			&\ge 0 .
		\end{aligned}
		\]
		Since \(v\in\mathcal P_L\) is arbitrary, \(\pi^*\) is a constrained exploratory equilibrium
		strategy.
	\end{proof}

	\begingroup
	\raggedright
	\renewcommand{\thesection}{Appendix \Alph{section}.}
	\section{Black–Scholes market with position constraints}
	\renewcommand{\thesection}{\Alph{section}}
	\makeatletter\protected@edef\@currentlabel{\thesection}\makeatother
	\label{app:constrained-bs}
	\endgroup

	We consider the Black--Scholes specialization of the model in Section~2,
	\[
		\frac{dS_t}{S_t}=\mu\,dt+\sigma\,dB_t,
		\qquad \sigma>0,
	\]
	where \(\mu\), \(\sigma\), and \(r\) are constant. The position is constrained
	to \(u_t\in[0,L]\), with \(L>0\), and \(\gamma,\lambda>0\).

	\begin{Proposition}[Constrained Black--Scholes equilibrium]
		\label{prop:constrained-bs-benchmark}
		An equilibrium policy is given by
		\begin{equation}
			\label{eq:bs-gaussian-parameters}
			\pi_{\mathrm{BS},L}^*
			=
			\mathcal N_{[0,L]}\!\left(M_{\mathrm{BS}},S_{\mathrm{BS}}^2\right),
			\qquad
			M_{\mathrm{BS}}=\frac{\mu-r}{(1+\gamma)\sigma^2},
			\qquad
			S_{\mathrm{BS}}^2=\frac{\lambda}{(1+\gamma)\sigma^2}.
		\end{equation}
		Its post-truncation moments are denoted by
		\[
			\bar u_{\mathrm{BS},L}^*
			:=\mathbb E_{\pi_{\mathrm{BS},L}^*}[U],
			\qquad
			q_{\mathrm{BS},L}^*
			:=\mathbb E_{\pi_{\mathrm{BS},L}^*}[U^2].
		\]
		Then the terminal log-return satisfies
		\begin{equation}
			\label{eq:bs-terminal-distribution}
			\begin{aligned}
				R_T^*\mid\mathcal F_t
				&\sim
				\mathcal N\!\left(
				R_t^*+b_{\mathrm{BS},L}^*(T-t),
				\,\sigma^2q_{\mathrm{BS},L}^*(T-t)
				\right),\\
				b_{\mathrm{BS},L}^*
				&:=r+(\mu-r)\bar u_{\mathrm{BS},L}^*
				-\frac{\sigma^2}{2}q_{\mathrm{BS},L}^*.
			\end{aligned}
		\end{equation}
		Without entropy regularization, the corresponding deterministic equilibrium position is
		\begin{equation}
			\label{eq:bs-deterministic-policy}
			u_{\mathrm{BS},L}^0
			:=\Pi_{[0,L]}(M_{\mathrm{BS}})
			=\min\{L,\max\{0,M_{\mathrm{BS}}\}\},
		\end{equation}
		and the exploration cost, measured by the entropy-free mean--variance
		performance loss, is
		\begin{equation}
			\label{eq:bs-exploration-cost-distance}
			C_{\mathrm{BS},L}^{\mathrm{exp}}(t)
			=
			\frac{(1+\gamma)\sigma^2}{2}(T-t)
			\left\{
			\mathbb E_{\pi_{\mathrm{BS},L}^*}
			\bigl[(U-M_{\mathrm{BS}})^2\bigr]
			-
			\min_{u\in[0,L]}(u-M_{\mathrm{BS}})^2
			\right\}
			\geq0.
		\end{equation}
	\end{Proposition}

	Here \(\mathcal N_{[0,L]}\) denotes the Gaussian law truncated to \([0,L]\).
	The parameters \(M_{\mathrm{BS}}\) and \(S_{\mathrm{BS}}^2\) are pre-truncation
	parameters; \(\bar u_{\mathrm{BS},L}^*\) and \(q_{\mathrm{BS},L}^*\) are its
	post-truncation mean and second moment. Their formulas are given in Appendix~A.

	\begin{proof}
		For an admissible time- and state-independent distribution
		\(\pi\in\mathcal P([0,L])\) with finite entropy, write
		\(\bar u^\pi=\mathbb E_\pi[U]\) and
		\(q^\pi=\mathbb E_\pi[U^2]\). From
		\eqref{eq:exploratory-return} and the objective definition,
		\[
			J(t,R;\pi)
			=
			R+(T-t)\left[
			r+(\mu-r)\bar u^\pi
			-\frac{(1+\gamma)\sigma^2}{2}q^\pi
			+\lambda H(\pi)
			\right].
		\]
		The objective rate is
		\[
			F_L(\pi)
			:=
			r+(\mu-r)\bar u^\pi
			-\frac{(1+\gamma)\sigma^2}{2}q^\pi
			+\lambda H(\pi).
		\]
		For \(f(u):=(\mu-r)u-(1+\gamma)\sigma^2u^2/2\), the Gibbs--KL
		identity gives
		\[
			F_L(\pi)
			=
			r+\lambda\log\!\int_0^L e^{f(u)/\lambda}\,du
			-\lambda D_{\mathrm{KL}}
			\!\left(\pi\Vert\pi_{\mathrm{BS},L}^*\right).
		\]
		Since \(r\) is independent of \(\pi\) and the KL divergence is nonnegative,
		\(\pi_{\mathrm{BS},L}^*\) uniquely maximizes \(F_L\), and hence the
		corresponding local exploratory optimization problem, with parameters given in
		\eqref{eq:bs-gaussian-parameters}. For any admissible deviation
		\(v\in\mathcal P([0,L])\) with finite entropy, let \(\pi^{h,v}\) use \(v\)
		on \([t,t+h)\) before resuming
		\(\pi_{\mathrm{BS},L}^*\). Constant coefficients give the exact identity
		\[
			J(t,R;\pi_{\mathrm{BS},L}^*)
			-
			J(t,R;\pi^{h,v})
			=
			h\left[
			F_L(\pi_{\mathrm{BS},L}^*)-F_L(v)
			\right]
			\geq0.
		\]
		This verifies Definition~\ref{def:constrained-equilibrium}. Integrating the
		constant-coefficient dynamics under the stationary policy gives
		\eqref{eq:bs-terminal-distribution}, while completing the square in the
		entropy-free mean--variance rate gives
		\eqref{eq:bs-exploration-cost-distance}; nonnegativity follows from
		\eqref{eq:bs-deterministic-policy}.
	\end{proof}
	
	For fixed pre-truncation parameters, the effective position and policy dispersion
	depend on \(L\). The exploration cost generally differs
	from \(\lambda(T-t)/2\) in the unconstrained model of \citet{DaiDongJia2023}.
	For fixed finite \(L\), the policy converges to \(\operatorname{Unif}[0,L]\) as
	\(\lambda\to\infty\), while the exploration cost approaches the finite limit
	obtained by substituting the uniform law's first two moments into
	\eqref{eq:bs-exploration-cost-distance}. The cost
	need not be monotone in \(L\): the truncated exploratory law depends on the bound,
	and so does the deterministic benchmark when the constraint binds.

	\begin{Corollary}[Zero-exploration limit of the constrained equilibrium policy]
		\label{cor:bs-zero-exploration-limit}
		Let \(V_{\mathrm{BS},L}^*(t,R;\lambda)\) denote the equilibrium value
		function in the Black--Scholes model. As \(\lambda\downarrow0\), the
		equilibrium policy converges weakly according to
		\begin{equation}
			\label{eq:bs-zero-exploration-policy}
			\pi_{\mathrm{BS},L}^*(\mathord\cdot;\lambda)
			\Longrightarrow
			\delta_{u_{\mathrm{BS},L}^0},
			\qquad
			u_{\mathrm{BS},L}^0
			=
			\Pi_{[0,L]}(M_{\mathrm{BS}}).
		\end{equation}
		Moreover,
		\begin{equation}
			\label{eq:bs-zero-exploration-value}
			\begin{aligned}
				\lim_{\lambda\downarrow0}
				V_{\mathrm{BS},L}^*(t,R;\lambda)
				&=V_{\mathrm{BS},L}^0(t,R)\\
				&=R+(T-t)
				\left[
				r+(\mu-r)u_{\mathrm{BS},L}^0
				-
				\frac{(1+\gamma)\sigma^2}{2}
				(u_{\mathrm{BS},L}^0)^2
				\right].
			\end{aligned}
		\end{equation}
	\end{Corollary}

	Since \(M_{\mathrm{BS}}\) is independent of \(\lambda\) and
	\(S_{\mathrm{BS}}^2\to0\) as \(\lambda\downarrow0\), the truncated-Gaussian
	equilibrium policy converges weakly to the Dirac measure at the constrained
	deterministic equilibrium position. The value-function convergence follows
	from the explicit representation in the proof of
	Proposition~\ref{prop:constrained-bs-benchmark} and the Laplace principle.
	
\endgroup

\section*{Declaration of Generative AI Use}

During the preparation of this manuscript, the authors used ChatGPT (OpenAI) as a supplementary tool to assist with language refinement. The authors reviewed and verified the relevant content and take full responsibility for the publication.

\bibliographystyle{manuscript-ime}
\nocite{DuarteDuarteSilva2024}
\nocite{Markowitz1952,Tobin1958,Mossin1968,Samuelson1969,Merton1969,%
  Merton1971,Merton1972,LiNg2000,ZhouLi2000,CuiGaoLiShi2022}
\nocite{sharpe1963simplified,samuelson1970fundamental,chamberlain1983characterization,%
  Hakansson1971,bajeux1998dynamic,lim2002meanvariance,zhouyin2003regime}
\nocite{Zariphopoulou1992,Peng1992,HuZhou2005,HuShiXu2022}
\bibliography{references}

\end{document}